\documentclass[10pt,reqno]{amsart}
\usepackage[T1]{fontenc}
\usepackage{lmodern,amssymb,mathtools,microtype}
\usepackage{tikz}
\usetikzlibrary{arrows.meta,decorations.markings}
\usepackage[colorlinks=true,urlcolor=blue,citecolor=blue,linkcolor=black]{hyperref}
\hypersetup{pdftitle={Contractible Fillings, Exotic Embeddings of Homology Three-Spheres, and Braided Surface Bundles},
 pdfauthor={Selman Akbulut, Anar Akhmedov, B. Doug Park, and Eylem Zeliha Yıldız}}
\newtheorem{mainthm}{Theorem}

\newtheorem{mainthmprime}{Theorem}

\newtheorem{theorem}{Theorem}[section]
\newtheorem{lemma}[theorem]{Lemma}
\newtheorem{corollary}[theorem]{Corollary}
\newtheorem{proposition}[theorem]{Proposition}
\theoremstyle{definition}
\newtheorem{example}[theorem]{Example}
\newcommand{\Int}{\operatorname{int}}
\newcommand{\Z}{\mathbb Z}
\newcommand{\Q}{\mathbb Q}
\newcommand{\id}{\mathrm{id}}
\title[Fillings, exotic embeddings, and braided surface bundles]{Contractible Fillings,\\
Exotic Embeddings of Homology Three-Spheres,\\
and Braided Surface Bundles}
\author{Selman Akbulut}
\address{G\"okova Geometry Topology Institute, Akyaka, Ula, Mu\u gla, T\"urkiye}
\email{akbulut.selman@gmail.com}
\author{Anar Akhmedov}
\address{School of Mathematics, University of Minnesota, Minneapolis, Minnesota 55455, USA}
\curraddr{Department of Mathematics, Harvard University, Cambridge, Massachusetts 02138, USA}
\email{akhmedov@umn.edu}
\author{B. Doug Park}
\address{Department of Pure Mathematics, University of Waterloo, Waterloo, Ontario N2L 3G1, Canada}
\email{bdpark@uwaterloo.ca}
\author{Eylem Zeliha Y{\i}ld{\i}z}
\address{G\"okova Geometry Topology Institute, Akyaka, Ula, Mu\u gla, T\"urkiye}
\email{eylemyildiz@gokovagt.org}
\date{December 8, 2026}
\begin{document}
\begin{abstract}
We construct infinitely many smooth embeddings of a fixed integral homology
three-sphere \(N\) in the standard \(S^4\). The embeddings are topologically
ambiently isotopic, and their complementary closures form two families of
pairwise nondiffeomorphic contractible four-manifolds. Every
orientation-compatible gluing of a member of one family to a member of the
other gives \(S^4\). The cut-open manifolds remain pairwise nondiffeomorphic
after independent local knottings. For a filling \(W\) in either family and
an oriented smooth rational homology four-sphere \(S\), the unoriented
diffeomorphism type of \(W\#S\) determines \(W\) within that family and the
oriented diffeomorphism type of \(S\). The same \(N\) therefore admits
infinitely many topologically ambiently isotopic embeddings in every such
\(S\), distinguished by either complementary closure. The embedding and
gluing conclusions in \(S^4\) also hold for irreducible integral homology
three-spheres of arbitrarily large simplicial volume. We also realize
prescribed finite arrays of oriented smooth homotopy four-spheres by
gluing contractible pieces, and periodic lists beginning with \(S^4\) by
powers of a single boundary diffeomorphism.

We construct a family of four-holed-sphere bundles over a pair of pants by
varying a positive full-twist exponent in the monodromy. The total spaces
are aspherical Stein fillings that embed smoothly in \(B^4\), and their
fundamental groups determine the exponent. Removing a fixed member of
this family from each inner filling gives pairwise nondiffeomorphic
cobordisms. Every such cobordism glues to every outer filling to recover
the same exterior in \(S^4\).
\end{abstract}
\maketitle

\section{Introduction}
Cutting the standard four-sphere $S^4$ along a smoothly embedded
connected closed oriented three-manifold $N$ gives two pieces with
boundaries $N$ and $-N$. Each piece is a filling of the corresponding boundary.
An integral homology three-sphere has the same integral homology as $S^3$,
and a contractible filling has the homotopy type of a point.

The first question is whether both contractible pieces can vary through
infinitely many diffeomorphism types while every pairing of an inner
piece with an outer piece still gives the standard $S^4$. Theorem~\ref{thm:fixedinfinite}
gives such families from smoothly embedded copies of a single $N$.
Subsequent results prescribe other four-manifolds as the outcomes of
selected gluings.

This paper grew out of questions Selman Akbulut asked Anar Akhmedov about the braided surface bundle described by Akhmedov and Park~\cite{AP} and Akhmedov's construction of Stein fillings from braided multisections~\cite{Stein}.

A \emph{local knotting} takes the connected sum in a ball of the
embedded three-manifold with a smooth embedding $S^3\subset S^4$.
The domain of the resulting embedding is again diffeomorphic to $N$,
since $N\#S^3\cong N$.

\pagebreak[3]
\begin{mainthm}\label{thm:fixedinfinite}
There is an integral homology three-sphere $N$ with infinitely many smooth embeddings $e_n\colon N\hookrightarrow\Int B^4\subset S^4$, mutually topologically ambiently isotopic relative to the complementary standard ball. Denote the closures of the two sides in $S^4$ by $V_n$ and $E_n$, with $V_n\subset\Int B^4$. Both are contractible. For every $n,m$ and every orientation-compatible boundary identification,
\[
                              V_n\cup_N E_m\cong S^4.
\]
Within each family the members are pairwise nondiffeomorphic. The compact manifolds obtained by cutting along the images are pairwise nondiffeomorphic even after independently applying local knottings to the embeddings and allowing a diffeomorphism to exchange the two sides.
\end{mainthm}

The next theorem gives the same gluing behavior for infinitely many
different boundary three-manifolds. A three-manifold is irreducible
when every smoothly embedded two-sphere bounds a three-ball. The
simplicial volume of an oriented closed manifold is the infimum of the
sums of the absolute coefficients of real singular cycles representing
the fundamental class.

\begin{mainthmprime}\label{thm:increasing-volume}
There are irreducible integral homology three-spheres $N_1,N_2,\ldots$
with strictly increasing simplicial volumes. For each fixed $r$, there
are infinitely many smooth embeddings
\[
            e_n\colon N_r\hookrightarrow\Int B^4\subset S^4,
\]
mutually topologically ambiently isotopic relative to the complementary
standard ball. Denote the closures of the two sides in $S^4$ by $V_n$
and $E_n$, with $V_n\subset\Int B^4$. Both are contractible. For every
$n,m$ and every orientation-compatible boundary identification,
\[
                          V_n\cup_{N_r}E_m\cong S^4.
\]
Within each family the members are pairwise nondiffeomorphic. The
compact manifolds obtained by cutting along the images are pairwise
nondiffeomorphic after independent local knottings, even when a
diffeomorphism may exchange the two sides.
\end{mainthmprime}

Corollary~\ref{cor:recover} asks how much of a filling remains
detectable after an interior connected sum. Let $S$ be an oriented
smooth rational homology four-sphere, meaning a manifold with the same
rational homology as $S^4$. The fillings can be chosen so that the
diffeomorphism type of $V_n\#S$ determines both $n$ and the oriented
diffeomorphism type of $S$, even after forgetting the orientation and
boundary marking of the sum. The same conclusion holds for $E_n\#S$.
The proof closes the boundary using two fixed caps. The first closure
is diffeomorphic to $S$. For the second closure, with the appropriate
orientation, the largest absolute value of the zero-dimensional
Seiberg--Witten invariants determines $n$.

\begin{figure}[htbp]
\centering
\begin{tikzpicture}[x=1cm,y=1cm,font=\small,line cap=round,line join=round]
  \foreach \offset/\idx in {0/n,5.24/m}{
    \begin{scope}[xshift=\offset cm]
      \fill[blue!7!white] (0,0) rectangle (4.88,1.94);
      \node at (.38,1.60) {$S^4$};
      \node at (4.18,.72) {$E_{\idx}$};
    \end{scope}
  }
  \path[draw=teal!65!black,fill=teal!19,line width=.85pt]
    (.86,.85) .. controls (.86,1.43) and (1.15,1.58) .. (1.76,1.49)
    .. controls (2.46,1.38) and (2.88,1.76) .. (3.06,1.22)
    .. controls (3.25,.67) and (2.71,.32) .. (2.15,.36)
    .. controls (1.54,.41) and (.86,.27) .. (.86,.85) -- cycle;
  \node at (2.02,.91) {$V_n$};
  \node (seamn) at (3.92,1.56) {$e_n(N)$};
  \draw[-{Stealth[length=1.4mm]},thin] (seamn.west) -- (3.04,1.30);
  \begin{scope}[xshift=5.24cm]
    \path[draw=teal!65!black,fill=teal!19,line width=.85pt]
      (.86,.87) .. controls (.83,1.44) and (1.38,1.66) .. (1.91,1.50)
      .. controls (2.40,1.35) and (2.84,1.56) .. (3.03,1.15)
      .. controls (3.22,.76) and (2.77,.45) .. (2.37,.44)
      .. controls (1.83,.43) and (1.64,.22) .. (1.22,.36)
      .. controls (.96,.44) and (.88,.65) .. (.86,.87) -- cycle;
    \node at (2.00,.92) {$V_m$};
    \node (seamm) at (3.91,1.57) {$e_m(N)$};
    \draw[-{Stealth[length=1.4mm]},thin] (seamm.west) -- (3.00,1.23);
  \end{scope}
\end{tikzpicture}
\caption{The outline in each panel is a copy of $N$. Gluing $V_n$ on the left to $E_m$ on the right gives $S^4$ for every orientation-compatible boundary identification.}

\label{fig:cross-gluing}
\end{figure}
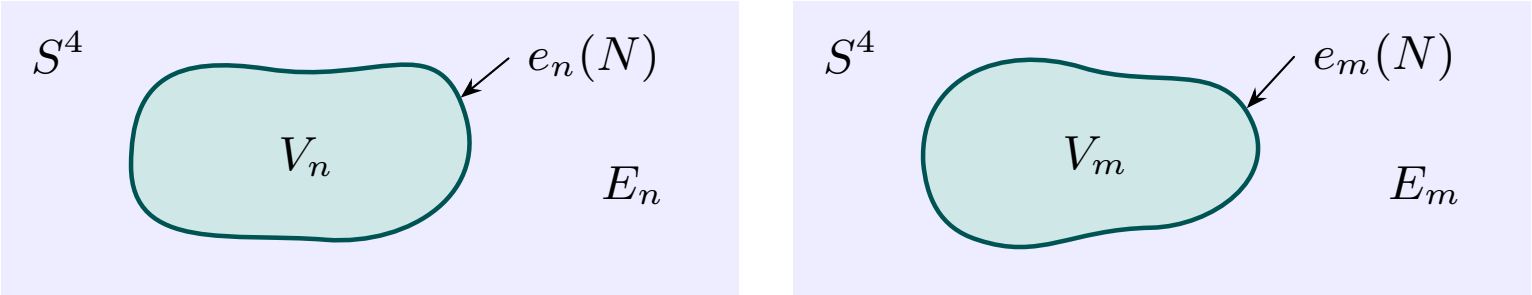

Akbulut and Yasui constructed arbitrarily large finite families of homeomorphic, pairwise nondiffeomorphic simply connected compact submanifolds of $S^4$ \cite[Corollary~1.6]{AkYasui}. Iida, Konno, Mukherjee, and Taniguchi observed that doubling exotic Mazur manifolds gives two topologically isotopic hypersurfaces distinguished by their complementary pieces \cite[Remark~1.12]{IKMT}. Auckly and Ruberman's infinite family has diffeomorphic complements \cite[Theorem~1.1]{AuR}. In Yasui's construction one complementary piece has fixed diffeomorphism type and the other varies \cite[proof of Theorem~10.7]{YasuiGenus}. In Theorem~\ref{thm:fixedinfinite}, either complementary piece determines the embedding index, and every inner piece glues to every outer piece to give the standard $S^4$ (Figure~\ref{fig:cross-gluing}).

A cork twist removes an embedded contractible four-manifold $C$ and
reglues it by a diffeomorphism $g$ of $\partial C$. In the terminology
of Akbulut~\cite[p.~2]{AkCorks}, the constructions of
Akbulut~\cite[Theorem~1]{AkInfinite} and Gompf~\cite{Gompf} give
\emph{infinite-order loose corks}, for which no Stein condition is
imposed on $C$. For the pair $(C,g)$ used here, gluing $C$ to an
oppositely oriented copy by
any power of $g$ gives $S^4$. Attaching $C$ by different powers of $g$ to
a second fixed exterior gives pairwise nondiffeomorphic closed manifolds
\cite[Proposition~2.1]{AuR}. The second exterior therefore provides a
fixed cap for distinguishing the smooth types of the fillings.

A diffeomorphism of unmarked fillings can change the boundary
identification. To control such changes, attach a cobordism $Y$ from
$\partial C$ to a new boundary $N$. Every orientation-preserving
self-diffeomorphism of $N$ extends over $Y$ by the identity on
$\partial C$ \cite{AR}. The cobordism has a right inverse
$Y'\colon N\to\partial C$, with $Y\cup_NY'$ diffeomorphic to the
product collar on $\partial C$. Removing the product collar from
a gluing reduces the calculation to the corresponding cork gluing.

Theorem~\ref{thm:increasing-volume} iterates the boundary modification.
At each stage, copies of the Kinoshita--Terasaka knot exterior contribute
positive relative simplicial volume. Meridional filling of the link
exterior recovers the preceding homology sphere, so each stage increases
the simplicial volume. The composite cobordism retains the boundary
extension and cancellation properties needed for the cork argument.

For comparison, in Kawauchi's imitation theory the fixed set of a
reflection of \(M\times I\) splits the product into two homology
cobordisms \cite[Lemma~1.1]{KawImitation}. For a closed connected
oriented three-manifold \(M\), the fixed set can be chosen hyperbolic,
with arbitrarily large volume and no nontrivial periodic
diffeomorphism \cite[Corollary~6.2]{KawHyperbolic}.

To prescribe a nonstandard gluing, the next construction uses a
hypothetical exotic homotopy four-sphere $\Sigma$. The two-by-two table places a
puncture of $\Sigma$ in one entry and $B^4$ in the other three.
Theorem~\ref{thm:fixedinfinite} and Theorem~\ref{thm:increasing-volume}
use only standard mixed gluings and hold independently of the existence
of $\Sigma$.

Write $M^\circ$ for $M$ with the interior of a closed coordinate ball
removed. Two compact manifolds are \emph{absolutely exotic} when the
underlying manifolds are homeomorphic and nondiffeomorphic with the
boundary markings forgotten. A cobordism $P$ from $N$ to $S^3$ has
incoming boundary $N$ and outgoing boundary $S^3$, with
$\partial P=(-N)\sqcup S^3$. Gluing a filling $V$ to $P$ along the
marked copy of $N$ gives $V\cup_N P$, a four-manifold with boundary
$S^3$. Attaching $B^4$ to the outgoing boundary gives the closed gluing.

\begin{theorem}\label{thm:four}
Let $\Sigma$ be a smooth homotopy four-sphere that is not diffeomorphic to $S^4$. There are absolutely exotic compact contractible four-manifolds $V_0,V_1$ with marked boundary an integral homology sphere $N$, and integral homology cobordisms $P_0,P_1$ from $N$ to $S^3$, such that the four gluings are given, up to diffeomorphism, by
\[
  \begin{array}{c|cc}
          & P_0 & P_1\\ \hline
      V_0 & B^4 & B^4\\
      V_1 & B^4 & \Sigma^\circ .
  \end{array}
\]
The cobordisms are homeomorphic relative to both boundary markings. No diffeomorphism between them carries incoming end to incoming end.
\end{theorem}

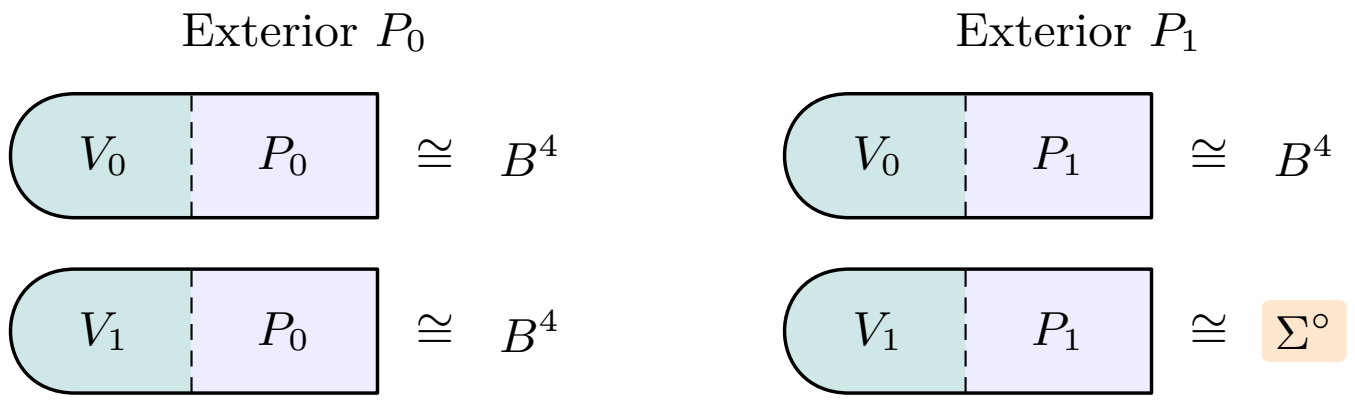
\begin{figure}[htbp]
\centering
\begin{tikzpicture}[x=1cm,y=1cm,font=\small,line join=round]
  \node at (1.99,2.34) {Exterior $P_0$};
  \node at (7.11,2.34) {Exterior $P_1$};
  \foreach \x/\y/\i/\j/\result in
      {0/1.52/0/0/{B^4}, 5.12/1.52/0/1/{B^4},
       0/.36/1/0/{B^4}, 5.12/.36/1/1/{\Sigma^\circ}}{
    \begin{scope}[shift={(\x,\y)}]
      \path[fill=teal!19] (1.24,.41) -- (.47,.41)
        .. controls (-.10,.41) and (-.10,-.41) .. (.47,-.41)
        -- (1.24,-.41) -- cycle;
      \fill[blue!7!white] (1.24,-.41) rectangle (2.47,.41);
      \draw[line width=.65pt] (2.47,.41) -- (.47,.41)
        .. controls (-.10,.41) and (-.10,-.41) .. (.47,-.41)
        -- (2.47,-.41) -- cycle;
      \draw[densely dashed,thin] (1.24,-.41) -- (1.24,.41);
      \node at (.66,0) {$V_{\i}$};
      \node at (1.85,0) {$P_{\j}$};
      \node at (2.85,0) {$\cong$};
      \ifnum\i\j=11
        \node[fill=orange!19,rounded corners=1.5pt,inner sep=2.5pt] at (3.48,0)
          {$\result$};
      \else
        \node at (3.48,0) {$\result$};
      \fi
    \end{scope}
  }
\end{tikzpicture}
\caption{The dashed seam is $N$ and the outgoing boundary is $S^3$. Replacing $V_0$ by $V_1$ preserves the standard ball in the first column and gives $\Sigma^\circ$ in the second.}

\label{fig:four-fillings}
\end{figure}

In the first column, both $V_0$ and $V_1$ give $B^4$ after gluing to
$P_0$, so both fillings embed in $\Int B^4$. Gluing to $P_1$ detects the
change from $V_0$ to $V_1$ and gives the prescribed $\Sigma^\circ$ in
the bottom-right entry (Figure~\ref{fig:four-fillings}).
Akbulut and Y{\i}ld{\i}z constructed absolutely exotic contractible Stein
pairs using invertible concordance \cite{AY}. The proof of
Theorem~\ref{thm:four} combines the relative cork theorem of~\cite{MS}
with the boundary extension construction of~\cite{AR}. Simplicity of
the cork gives the standard first column. Tightness of the cork
embedding gives the boundary-relative homeomorphism of $P_0$ and $P_1$.

\begin{corollary}\label{cor:equiv}
Every exotic compact four-ball with boundary diffeomorphic to $S^3$ occurs as the fourth entry of the table in Theorem~\ref{thm:four}. The existence of such a table is equivalent to the existence of an exotic smooth homotopy four-sphere.
\end{corollary}

The finite cork theorem realizes a finite list by twists of one cork
\cite[Theorem~3.1]{MS}. In a rectangular array, the row index specifies
the filling and the column index specifies the exterior. A two-by-two
table at position $(a,b)$ isolates the prescribed sphere $\Sigma_{ab}$.
The row-$i$ filling uses the twist at positions with $a=i$, and the
column-$j$ exterior uses the corresponding choice of cap at positions
with $b=j$. Boundary connected sums along a tree combine the pieces.
Both choices occur together only at $(a,b)=(i,j)$. All other positions
contribute $S^4$, so the closed gluing gives $\Sigma_{ij}$. Rows and
columns are compared as ordered lists of oriented diffeomorphism types.

\begin{theorem}\label{thm:array}
Let $(\Sigma_{ij})_{1\le i\le r,\,1\le j\le s}$ be a finite nonempty rectangular array of oriented smooth homotopy four-spheres. There exist an integral homology three-sphere $N$, compact contractible four-manifolds $V_1,\ldots,V_r$ with marked boundary $N$, and integral homology cobordisms $P_1,\ldots,P_s$ from $N$ to $S^3$ such that
\[
                    V_i\cup_N P_j\ \cong\ \Sigma_{ij}^{\circ}
                    \qquad(1\le i\le r,\ 1\le j\le s)
\]
by orientation-preserving diffeomorphisms. The capped exteriors $E_j=P_j\cup_{S^3}B^4$ are contractible and satisfy $V_i\cup_N E_j\cong\Sigma_{ij}$. Both the closed and punctured gluing formulas hold for every orientation-compatible identification at $N$. The $V_i$ are mutually homeomorphic relative to $N$, and the $P_j$ are mutually homeomorphic relative to both ends.

Distinct rows give nondiffeomorphic $V_i$. Distinct columns give nondiffeomorphic $P_j$ and also nondiffeomorphic $E_j$. These distinctions hold for the underlying smooth manifolds with no boundary markings or orientations prescribed.
\end{theorem}

Apply Theorem~\ref{thm:array} to a square array with $S^4$ on the diagonal
and a fixed exotic sphere $\Sigma$ at every off-diagonal entry. The
diagonal pairs give standard balls, while every off-diagonal pair gives
$\Sigma^\circ$. Capping the diagonal gluings gives the following
embeddings.

\begin{theorem}\label{thm:embeddings}
Suppose that an exotic smooth homotopy four-sphere $\Sigma$ exists. For each $m\ge2$ there are an integral homology three-sphere $N$ and $m$ smooth embeddings of $N$ in the interior of a fixed standard $B^4\subset S^4$. The embeddings are mutually topologically ambiently isotopic by isotopies fixed on the complementary standard ball.

Write $V_i$ for the closure of the inner component in $B^4$, $P_i$ for the closure of the component meeting $\partial B^4$, and $E_i$ for the result of capping $P_i$ in $S^4$. Both complementary components in $S^4$ have contractible closures. Within each of the three families $(V_i)$, $(P_i)$, and $(E_i)$, the members are pairwise nondiffeomorphic. Moreover, the compact manifolds obtained by cutting $S^4$ open along the images are pairwise nondiffeomorphic, even allowing an interchange of components. For every orientation-compatible identification at $N$,
\[
                  V_i\cup_N P_j\ \cong\ \Sigma^\circ
                  \qquad \text{whenever }i\ne j.
\]
\end{theorem}

Here $N$ may depend on both $m$ and $\Sigma$. The proofs of Theorems~\ref{thm:array} and~\ref{thm:embeddings} are in Section~\ref{sec:arrays}.

We now realize each row and each column by infinitely many pairwise
nondiffeomorphic fillings, even when some rows or columns of the array
agree. Akbulut and Ruberman passed from relative smoothings of a
contractible manifold to absolutely distinct fillings
\cite[Theorem~5.3]{AR}; see also Yasui's construction from inequivalent
cork markings \cite[Corollary~3.13]{YasuiGenus}. The next theorem combines
this distinction with the prescribed gluing array.

\begin{mainthm}\label{thm:repeated}
Given a finite nonempty array $(\Sigma_{ab})$ of oriented smooth homotopy four-spheres, there are an integral homology three-sphere $N$ and compact contractible manifolds $V_{a,n}$ and $E_{b,m}$, indexed by the rows and columns and by $n,m\ge0$, with respective marked boundaries $N$ and $-N$. For every orientation-compatible identification,
\[
                      V_{a,n}\cup_N E_{b,m}\cong\Sigma_{ab}.
\]
All members of each family are homeomorphic relative to their boundary markings. Distinct indices $(a,n)$ give nondiffeomorphic underlying smooth manifolds, and the same holds for distinct $(b,m)$, even when some rows or columns coincide.
\end{mainthm}

These fillings can also be distinguished after taking interior connected
sums with arbitrary oriented smooth rational homology four-spheres. Let
$\mathcal Q_4$ be the connected-sum monoid of oriented diffeomorphism
classes of such spheres. Write $[S]_+$ for the oriented diffeomorphism
class of $S$, and $[W]$ for the diffeomorphism class of a compact manifold
$W$ after forgetting its orientation and boundary marking.

\begin{corollary}\label{cor:recover}
The families in Theorem~\ref{thm:repeated} can be chosen so that the maps
\[
 (a,n,[S]_+)\longmapsto [V_{a,n}\#S],\qquad
 (b,m,[S]_+)\longmapsto [E_{b,m}\#S]
\]
are each injective, with $[S]_+\in\mathcal Q_4$. For any two such spheres $S,T$, every orientation-compatible gluing gives
\[
 (V_{a,n}\#S)\cup_N(E_{b,m}\#T)\cong S\#\Sigma_{ab}\#T
\]
as oriented manifolds.
\end{corollary}

The recovery of the outer filling also allows a change of ambient
manifold. Place the embeddings of Theorem~\ref{thm:fixedinfinite} in a
coordinate ball of an oriented smooth rational homology four-sphere
$\Omega$. The inner closure is still $V_n$, and the outer closure
becomes $E_n\#\Omega$. Corollary~\ref{cor:recover} distinguishes the
outer closures after this connected sum. For earlier embeddings of a
fixed three-manifold in every smooth four-manifold, see
\cite[Corollary~10.9]{YasuiGenus}.

\begin{corollary}\label{cor:ambient}
There is an integral homology three-sphere $N$ such that every oriented smooth rational homology four-sphere $\Omega$ contains infinitely many mutually topologically ambiently isotopic embeddings of $N$. The inner closures are contractible. The outer closures are rational homology balls with fundamental group $\pi_1(\Omega)$. Gluing any inner closure to any outer closure by any orientation-compatible identification recovers $\Omega$. Within each family the closures are pairwise nondiffeomorphic. The embeddings can be chosen so that their cut-open manifolds remain pairwise nondiffeomorphic after independent local knottings, even allowing the two sides to be exchanged.
\end{corollary}

For the square array with standard diagonal and constant exotic entry
$\Sigma$ off the diagonal, each diagonal position gives infinitely many
embeddings in $S^4$. An inner filling and an outer filling associated to
the same diagonal position always glue to give $S^4$; those associated to
different diagonal positions give $\Sigma$. Section~\ref{sec:infinite}
distinguishes the cut-open manifolds across all these collections after
independent local knottings.

A separate question concerns repeated gluing by powers of one
boundary diffeomorphism. Melvin and Schwartz realize a finite cyclic
list by a boundary map of finite order \cite[Theorem~3.1]{MS}.
Theorem~\ref{thm:periodic} realizes the same prescribed list. After
$m$ further applications of the boundary map $f$, the gluing returns
to the same oriented diffeomorphism type. In the construction, every
nonzero power of $f$, including $f^m$, fails to extend smoothly
over the first contractible piece.

\begin{mainthm}\label{thm:periodic}
Let $m\ge2$ and let $T_0,\ldots,T_{m-1}$ be oriented smooth homotopy four-spheres with $T_0=S^4$. There exist compact oriented contractible four-manifolds $P,Q$, with boundaries marked by $M,-M$ for an integral homology three-sphere $M$, and an orientation-preserving diffeomorphism $f\colon M\to M$ such that
\[
                      P\cup_{f^k}Q\cong T_{k\bmod m}
                      \qquad\text{for every }k\in\Z
\]
by orientation-preserving diffeomorphisms. No nonzero power of $f$ extends to a diffeomorphism of $P$. In particular, $[f]$ has infinite order in the mapping class group of $M$.
\end{mainthm}

Take $T_1=\cdots=T_{m-1}=\Sigma$ for a prescribed oriented exotic sphere $\Sigma$. In Section~\ref{subsec:periodic} we use the powers $f^i$ and $f^{-j}$ to construct contractible fillings $V_i,E_j$ over a fixed homology sphere $N_m$ with
\begin{equation}\label{eq:modular}
 V_i\cup_{N_m}E_j\cong
 \begin{cases}
 S^4,& i\equiv j\pmod m,\\
 \Sigma,& i\not\equiv j\pmod m,
 \end{cases}
 \qquad i,j\ge0
\end{equation}
for every orientation-compatible identification. For $0\le i,j<m$, the
gluing is standard exactly when $i=j$. This pattern then repeats with
period $m$. Proposition~\ref{prop:diagonalbound} shows that repeating
these pieces and taking independent connected sums with rational
homology four-spheres cannot produce a larger table with standard
diagonal and the same exotic sphere $\Sigma$ at every off-diagonal
entry. It remains open whether one can obtain an infinite standard
diagonal over a fixed homology three-sphere, with the same prescribed
exotic $\Sigma$ at every off-diagonal entry.

Section~\ref{sec:standard} proves Theorems~\ref{thm:fixedinfinite}
and~\ref{thm:increasing-volume}.
Section~\ref{sec:glue} gives the two-by-two construction and determines
which knots in \(S^3\) can be joined by a smooth annulus to the marked
curve \(\gamma\) on the boundary of the Akbulut cork, first in a fixed
marked exterior and then when the integral
homology cobordism is allowed to vary. Section~\ref{sec:gluings} contains
the constructions of finite gluing arrays and infinite families,
together with the connected-sum recovery and periodic gluing results.

The second part of the paper uses a fixed surface bundle as a
submanifold of the contractible fillings. Section~\ref{sec:bundles}
first constructs a family $\mathcal E_k$, $k\ge1$, with four-holed-sphere
fiber and base a pair of pants, a sphere with three open disks removed.
A monodromy is the return map of the fiber around a loop in the base.
Around one boundary circle, the monodromy exchanges two holes by a
half-twist. Around a second circle, the monodromy applies $k$ full
twists to a pair sharing one hole with the first pair. The twists use
the standard adjacent braid arcs. The first two monodromies determine
the third. Each $\mathcal E_k$ is an aspherical Stein filling and
embeds smoothly in $B^4$. The group $\pi_1(\mathcal E_k)$ determines
$k$. After capping the fiber boundary circles by disks with marked
centers, the third monodromy has finite order up to isotopy on the
marked fiber precisely when $k=1$
(Propositions~\ref{prop:thirdface} and~\ref{prop:stein-braid-power}).
Doubling the base gives, for each \(g\ge2\), embeddings of the same
three-component surface in \(\Sigma_g\times S^2\) whose complement
groups distinguish all the twist exponents
(Theorem~\ref{thm:closed-braid-exteriors}).

Set $E=\mathcal E_1$ and remove a copy of $E$ from a coordinate ball
in each $V_n$. The resulting cobordisms are pairwise nondiffeomorphic,
and gluing any such cobordism to any $E_m$ gives the same exterior of
$E$ in $S^4$ (Corollary~\ref{cor:drilled}).

Section~\ref{sec:torus} studies a second placement of $E$, obtained by
attaching pieces called knot bars and then capping the resulting
boundary. The four core tori of the caps are parallel to four tori
in $E$. The classes of the four tori extend to a basis of $H_2(E;\Z)$
(Proposition~\ref{prop:swept}).

With $E$ and the attaching data fixed, replace the unknot by the
right-handed trefoil in one or both knot bars. The scalar matching
equations give conditions on traces of matrices in the associated
representations. For a trefoil in bar $03$ and the unknot in bar
$12$, the calculation uses irreducible trefoil characters and projects
the solutions onto two trace coordinates. The Zariski closure of the
projection is an irreducible curve with smooth projective model of
genus five. For trefoils in both bars, one component of the solution
set carries four algebraically independent squared polygon traces
(Proposition~\ref{prop:trefoil-traces}). The individual polygon
circles match along a formal family in this case, and the last cap
gives two maps between specified bidegrees of the exterior module
(Propositions~\ref{prop:formal-trefoil} and~\ref{prop:trefoil-cap-quotient}).
For both substitutions,
linear independence of the empty filling and an oppositely oriented
pair of cap-framed parallels of the polygon-zero torus in the closed
skein lasagna module remains open.

Section~\ref{sec:fixed} returns to the gluing problem. Suppose that
$X$ is a smooth homotopy four-sphere whose puncture $X^\circ$ admits
no smooth embedding in the standard $S^4$. In the decomposition
$X^\circ=V_1\cup_N P_1$ of Theorem~\ref{thm:four}, both $V_1$ and
$P_1$ embed smoothly in $B^4$. Proposition~\ref{prop:prescribed}
starts instead with a prescribed embedding of a contractible
four-manifold $V$ in another such manifold $A$. We construct a
cobordism from $\partial V$ to $S^3$ whose union with $V$ contains
$A$ with the given copy of $V$ and admits no smooth embedding in $S^4$.

\section{The embeddings in the standard four-sphere}\label{sec:standard}

We use the invertible cobordism of Akbulut and Ruberman
\cite[proof of Theorem~A]{AR}. Yasui observed that its reverse is
an inverse relative to both ends \cite[Remark~3.12(1)]{YasuiGenus}.
He also showed that attaching this cobordism to a cork with
inequivalent markings gives pairwise nondiffeomorphic fillings even
after the markings are forgotten \cite[Corollary~3.13]{YasuiGenus}.
In Theorem~\ref{thm:fixedinfinite} we use the cobordism and its
inverse on opposite sides, reducing every mixed gluing to a twisted
double of the cork \cite[Proposition~2.1(2)]{AuR}.

\begin{lemma}\label{lem:boundary}
For every closed oriented integral homology three-sphere \(M\), there
exist an integral homology three-sphere \(N\) and smooth integral homology
cobordisms \(Y\colon M\to N\) and \(Y'\colon N\to M\) satisfying
\[
                  Y\cup_NY'\cong M\times I
\]
relative to both copies of \(M\). The inclusions of the incoming copy
\(M_{\mathrm{in}}\) into \(Y\) and the outgoing copy
\(M_{\mathrm{out}}\) into \(Y'\) induce isomorphisms
\(\pi_1(M_{\mathrm{in}})\to\pi_1(Y)\) and
\(\pi_1(M_{\mathrm{out}})\to\pi_1(Y')\), respectively.
Every orientation-preserving self-diffeomorphism of \(N\) extends
over \(Y\) by a diffeomorphism equal to the identity on \(M\).
The three-manifold \(N\) admits no orientation-reversing
self-diffeomorphism.
\end{lemma}

\begin{proof}
By \cite[Corollary~2.5 and the subsequent remark]{AR}, \(M\) contains
a link with at least four components. The link exterior is hyperbolic
and has trivial orientation-preserving isometry group. For any such
link, equip each component with the Seifert zero framing and use the
same invertible concordance from the unknot to the Kinoshita--Terasaka
knot \(J\) on each component \cite[Proposition~2.6]{AR}. All copies of
\(E(J)\) then have the same induced orientation. Puncturing the
complementary slice disk in the unknotted double gives the inverse
concordance. The composite concordance is the product relative to
both ends, so the construction of \cite[Lemma~2.3]{AR} gives
\(Y\cup_NY'\cong M\times I\) relative to the two copies of \(M\).
The concordance exteriors are homology cobordisms relative to the
vertical boundary. Consequently, \(Y\) and \(Y'\) are integral
homology cobordisms and \(N\) is an integral homology sphere.

Both slice disk exteriors have fundamental group \(\Z\)
\cite[Proposition~2.6]{AR}. The local exterior of a puncture and the intersection with the
remaining exterior both have group \(\Z\), generated by the same
meridian. Van Kampen's theorem therefore identifies the fundamental
groups of the punctured and unpunctured disk exteriors. Applying \cite[Lemma~2.3]{AR} at
the unknot end of each concordance gives the isomorphisms
\(\pi_1(M)\cong\pi_1(Y)\) and \(\pi_1(M)\cong\pi_1(Y')\)
induced by inclusion.

Every orientation-preserving self-diffeomorphism of \(N\) extends
over \(Y\) relative to \(M\) by \cite[\S3, proof of Theorem~A]{AR},
after a collar isotopy at \(M\). In the JSJ decomposition of \(N\),
the hyperbolic link exterior has at least four boundary tori, and each
copy of \(E(J)\) has one boundary torus. Thus every self-diffeomorphism
of \(N\) permutes the copies of \(E(J)\) up to isotopy. An
orientation-reversing self-diffeomorphism of \(N\) would therefore
induce an orientation-reversing self-diffeomorphism of the oriented
exterior \(E(J)\). By Gordon and Luecke's surgery theorem \cite{GL},
every self-diffeomorphism of \(E(J)\) preserves the meridional slope.
An orientation-reversing self-diffeomorphism of \(E(J)\) would
therefore extend to an orientation-reversing diffeomorphism of
\((S^3,J)\). In the convention of \cite{KnotAtlas}, the extreme
exponents of the normalized Jones polynomial of \(11n42\) are
\(-6\) and \(4\). The polynomial distinguishes \(J\) from the
mirror of \(J\), a contradiction.
\end{proof}

\begin{proof}[Proof of Theorem~\ref{thm:fixedinfinite}]
Take the infinite-order loose cork $(C,g)\subset X$ of
\cite[Proposition~2.1]{AuR} with $C=C(2,1;-2)$, using
\cite{Gompf,Tange}, and put $F=\overline{X\setminus C}$.
Use gluing maps from left to right, replacing $g$ by $g^{-1}$ if
necessary. For every $k\in\Z$,
\begin{equation}\label{eq:inftests}
 C\cup_{g^k}(-C)\cong S^4,\qquad X_k=C\cup_{g^k}F,\qquad
 X_k\cong X_\ell\ \Longrightarrow\ k=\ell
\end{equation}
in the oriented category. The cap $F$ distinguishes all powers of $g$,
and the cap $-C$ gives $S^4$ for every power.

Apply Lemma~\ref{lem:boundary} to \(M=\partial C\). For \(n,m\geq0\) set
\[
      V_n=C\cup_{g^n}Y,\qquad E_m=Y'\cup_{g^{-m}}(-C).
\]
Van Kampen's theorem at the two $M$ ends gives
$\pi_1(V_n)=\pi_1(E_m)=1$. The homology cobordism properties of
$Y$ and $Y'$ give acyclicity, hence contractibility, of $V_n$ and
$E_m$. The homeomorphic extensions of the powers of $g$ over $C$
identify the $V_n$ relative to an $N$-collar and the $E_m$ relative
to a $(-N)$-collar.

With the prescribed markings, cancellation of $Y\cup_NY'$ gives
\[
              V_n\cup_N E_m\cong C\cup_{g^{n-m}}(-C)\cong S^4.
\]
Every orientation-compatible identification differs from the
prescribed gluing by an orientation-preserving self-diffeomorphism
of $N$. The boundary extension property of Lemma~\ref{lem:boundary}
therefore gives the same formula for all orientation-compatible
identifications.

To distinguish the two families, define the fixed caps
\[
       R=Y'\cup_{\id}F,\qquad T=(-F)\cup_{\id}Y .
\]
Cancellation of $Y\cup_NY'$ gives
\[
       V_n\cup_N R\cong X_n,\qquad T\cup_N E_m\cong -X_m .
\]
Reversing the gluing order in the second formula replaces $g^{-m}$ by
$g^m$. Chirality of $N$ forces any diffeomorphism $V_n\to V_p$ to
preserve orientation. The extension across $Y$ in $V_p$ corrects the
boundary map, so attaching $R$ gives $X_n\cong X_p$. Equation~\eqref{eq:inftests}
implies $n=p$. A diffeomorphism $E_m\to E_q$ also preserves orientation.
The extension across $Y$ in $T$ permits capping by $T$, giving
$-X_m\cong -X_q$ and hence $m=q$.

Puncture each $E_n$ at the same parametrized ball in the common collar
at $N$. A parametrized ball in the standard $S^4$ is ambiently
isotopic to a round ball by shrinking the ball into a chart.
Consequently, each punctured diagonal union is diffeomorphic to the
standard $B^4$ relative to the outgoing marking \cite{Cerf}. The
boundary-relative homeomorphisms of $V_n$ and $E_n$ agree along $N$
and fix the puncture collar of $E_n$. The resulting homeomorphisms
of $B^4$ fix $S^3$ and carry $e_n$ to $e_m$ for every $n,m$. The Alexander trick gives topological ambient isotopies
relative to $S^3$. Extension by the identity on the complementary
ball gives the required isotopies in $S^4$.

An oriented homotopy four-sphere $U$ is a \emph{unit} if
$U\#U'\cong S^4$ for some oriented homotopy sphere $U'$. The units
form a group of oriented diffeomorphism classes under connected sum.
The complementary closures $D_1,D_2$ of a smooth $S^3\subset S^4$
are acyclic by Alexander duality, and
$\pi_1(D_1)*\pi_1(D_2)=1$ by van Kampen's theorem. Capping $D_1,D_2$
gives oriented homotopy spheres $U_1,U_2$ with
$U_1\#U_2\cong S^4$. For each complementary closure $W$ of an
embedding of $N$, local knotting replaces $W$ by
$W\natural D_i\cong W\#U_i$ for the corresponding $i$.
The identification follows by puncturing $U_i$ in the capping ball
and forming the interior connected sum in a boundary collar of $W$.

Consider unoriented diffeomorphism classes modulo connected sum with
units. Orientation reversal preserves the set of units, so the
equivalence relation is well defined. Suppose $V_n\#U\cong V_p$
for a unit $U$. Chirality of $N$ forces the diffeomorphism to
preserve orientation. Correct the boundary map on $V_p$ and attach
$E_0$. The mixed gluing formula gives $U\cong S^4$. Attaching $R$
then gives $X_n\cong X_p$ and $n=p$. If $E_m\#U\cong E_q$, the
same orientation argument applies. The boundary map extends over
$Y\subset V_0$, and capping by $V_0$ gives $U\cong S^4$. Capping by $T$ then gives
$-X_m\cong -X_q$ and $m=q$.

In the quotient by connected sum with units, each unordered pair
$\{[V_n],[E_n]\}$ occurs at most twice because the classes $[V_n]$
are distinct. Retain infinitely many distinct pairs. Independent
local knottings preserve the unordered pairs, and any diffeomorphism
of cut-open manifolds induces equality of the corresponding unordered
pairs, including under exchange of the complementary closures.
\end{proof}

\begin{proof}[Proof of Theorem~\ref{thm:increasing-volume}]
Take $C=C(2,1;-2)$ as in the proof of Theorem~\ref{thm:fixedinfinite}
and set $N_0=\partial C$. Let $J$ be the Kinoshita--Terasaka knot and
put $c=\|E(J),\partial E(J)\|$ for the relative simplicial volume of
$E(J)$. The finite-volume hyperbolic structure on $\Int E(J)$ gives
$c>0$.

For each $i\geq 1$, choose a link of $q_i\geq 4$ components in $N_{i-1}$
with hyperbolic exterior $P_i$ and trivial orientation-preserving
isometry group \cite[Corollary~2.5 and the subsequent remark]{AR}.
Apply Lemma~\ref{lem:boundary} using the chosen link. The outgoing
end $N_i$ is obtained by gluing a copy of $E(J)$ to each boundary
torus of $P_i$, interchanging the meridian and the Seifert longitude.
The braid construction below specifies a link for $i=1$.
The cobordisms $Y_i\colon N_{i-1}\to N_i$ and
$Y_i'\colon N_i\to N_{i-1}$ satisfy Lemma~\ref{lem:boundary}.
In particular, $N_i$ is an integral homology sphere. The hyperbolic
pieces are irreducible with incompressible boundary, so gluing along
the boundary tori gives an irreducible manifold.

Meridional filling of $P_i$ recovers $N_{i-1}$. Additivity along
incompressible tori and monotonicity under Dehn filling
\cite[Theorem~1.3 and Corollary~1.4]{BBFIPP} give
\[
    \|N_i\|=\|P_i,\partial P_i\|+q_i c
         \geq \|N_{i-1}\|+4c.
\]

Fix $r$. Form $Y\colon N_0\to N_r$ by composing $Y_1,\ldots,Y_r$
and $Y'\colon N_r\to N_0$ by composing $Y_r',\ldots,Y_1'$.
Successive cancellations of $Y_i\cup_{N_i}Y_i'$ for
$i=r,r-1,\ldots,1$ give $Y\cup_{N_r}Y'\cong N_0\times I$
relative to both copies of $N_0$. Mayer--Vietoris gives the integral
homology cobordism property for both composites. Starting at the
$N_0$ ends, attach $Y_i$ along the incoming copy of $N_{i-1}$ and
$Y_i'$ along the outgoing copy of $N_{i-1}$. Both inclusions induce
isomorphisms on $\pi_1$, so van Kampen's theorem gives the
isomorphisms $\pi_1(N_0)\cong\pi_1(Y)$ and
$\pi_1(N_0)\cong\pi_1(Y')$ induced by inclusion. An
orientation-preserving self-diffeomorphism of $N_r$ extends over
$Y_r$ relative to $N_{r-1}$. A collar isotopy makes the extension
equal to the identity near the incoming boundary of $Y_r$, permitting
extension by the identity over $Y_1,\ldots,Y_{r-1}$.
Lemma~\ref{lem:boundary} also gives chirality of $N_r$.

The pair $Y,Y'$ therefore satisfies the hypotheses of the construction
in the proof of Theorem~\ref{thm:fixedinfinite}. Set
$V_n=C\cup_{g^n}Y$ and $E_m=Y'\cup_{g^{-m}}(-C)$.
The proof of Theorem~\ref{thm:fixedinfinite} gives contractibility,
the mixed gluing formula, the pairwise nondiffeomorphism within each
family, and the relative ambient isotopies. For the local-knotting
conclusion, retain an infinite subsequence with distinct unordered
pairs of complementary diffeomorphism classes modulo connected sum
with units, as in the proof of Theorem~\ref{thm:fixedinfinite}.
\end{proof}

\par\noindent
\begin{minipage}{\linewidth}
\subsection*{A ten-strand braid for the first stage}

In the braid words below, $i$ denotes $\sigma_i$ and $-i$ denotes
$\sigma_i^{-1}$ for $i>0$. In the ten-strand braid group, set
\[
\begin{aligned}
 u&=[-1,-1,-2,1,3,-2,3], & v&=[4,4,5,-4,-6,5,-6],\\
 D&=(\sigma_9\cdots\sigma_1)(\sigma_1\cdots\sigma_9),
 & B&=u\,\sigma_7^2\,v\,\sigma_8^2\,D .
\end{aligned}
\]

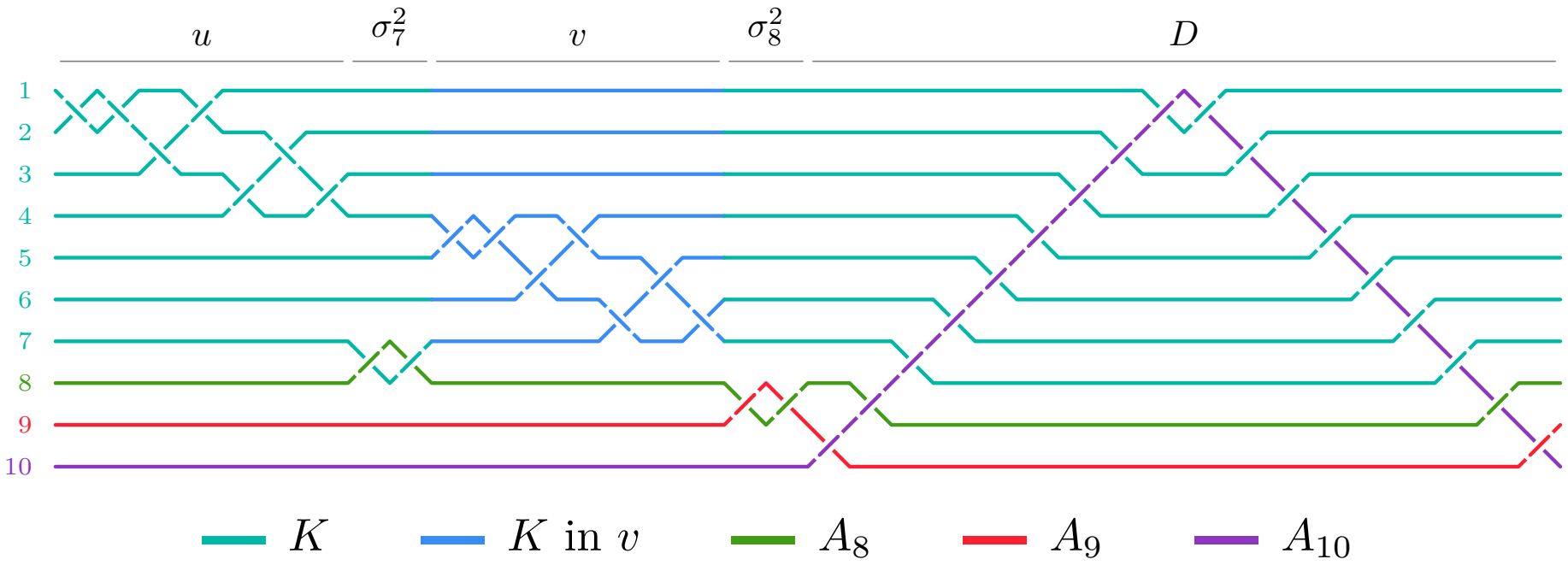
\begingroup
\definecolor{AprimeK}{HTML}{00B8A7}
\definecolor{AprimeSky}{HTML}{378CF5}
\definecolor{AprimeEight}{HTML}{419D16}
\definecolor{AprimeNine}{HTML}{FA2032}
\definecolor{AprimeTen}{HTML}{8D35BE}
\begin{center}
\resizebox{.96\linewidth}{!}{%
\begin{tikzpicture}[x=4.15mm,y=4.15mm,line width=1.05pt,line cap=round,line join=round]
\draw[AprimeK] (0,0) -- (1,-1) -- (2,0) -- (3,0) -- (4,-1) -- (5,-1) -- (7,-3) -- (9,-3);
\draw[AprimeSky] (9,-3) -- (10,-4) -- (11,-3) -- (12,-3) -- (13,-4) -- (14,-4) -- (16,-6);
\draw[AprimeK] (16,-6) -- (20,-6) -- (21,-7) -- (33,-7) -- (34,-6) -- (36,-6);
\draw[AprimeK] (0,-1) -- (1,0) -- (3,-2) -- (4,-2) -- (5,-3) -- (6,-3) -- (7,-2) -- (9,-2);
\draw[AprimeSky] (9,-2) -- (16,-2);
\draw[AprimeK] (16,-2) -- (24,-2) -- (25,-3) -- (29,-3) -- (30,-2) -- (36,-2);
\draw[AprimeK] (0,-2) -- (2,-2) -- (4,0) -- (9,0);
\draw[AprimeSky] (9,0) -- (16,0);
\draw[AprimeK] (16,0) -- (26,0) -- (27,-1) -- (28,0) -- (36,0);
\draw[AprimeK] (0,-3) -- (4,-3) -- (6,-1) -- (9,-1);
\draw[AprimeSky] (9,-1) -- (16,-1);
\draw[AprimeK] (16,-1) -- (25,-1) -- (26,-2) -- (28,-2) -- (29,-1) -- (36,-1);
\draw[AprimeK] (0,-4) -- (9,-4);
\draw[AprimeSky] (9,-4) -- (10,-3) -- (12,-5) -- (13,-5) -- (14,-6) -- (15,-6) -- (16,-5);
\draw[AprimeK] (16,-5) -- (21,-5) -- (22,-6) -- (32,-6) -- (33,-5) -- (36,-5);
\draw[AprimeK] (0,-5) -- (9,-5);
\draw[AprimeSky] (9,-5) -- (11,-5) -- (13,-3) -- (16,-3);
\draw[AprimeK] (16,-3) -- (23,-3) -- (24,-4) -- (30,-4) -- (31,-3) -- (36,-3);
\draw[AprimeK] (0,-6) -- (7,-6) -- (8,-7) -- (9,-6);
\draw[AprimeSky] (9,-6) -- (13,-6) -- (15,-4) -- (16,-4);
\draw[AprimeK] (16,-4) -- (22,-4) -- (23,-5) -- (31,-5) -- (32,-4) -- (36,-4);
\draw[AprimeEight] (0,-7) -- (7,-7) -- (8,-6) -- (9,-7) -- (16,-7) -- (17,-8) -- (18,-7) -- (19,-7) -- (20,-8) -- (34,-8) -- (35,-7) -- (36,-7);
\draw[AprimeNine] (0,-8) -- (16,-8) -- (17,-7) -- (19,-9) -- (35,-9) -- (36,-8);
\draw[AprimeTen] (0,-9) -- (18,-9) -- (27,0) -- (36,-9);
\draw[AprimeK,preaction={draw=white,line width=3.5pt}] (0.28,-0.28) -- (0.72,-0.72);
\draw[AprimeK,preaction={draw=white,line width=3.5pt}] (1.28,-0.28) -- (1.72,-0.72);
\draw[AprimeK,preaction={draw=white,line width=3.5pt}] (2.28,-1.28) -- (2.72,-1.72);
\draw[AprimeK,preaction={draw=white,line width=3.5pt}] (3.28,-0.72) -- (3.72,-0.28);
\draw[AprimeK,preaction={draw=white,line width=3.5pt}] (4.28,-2.72) -- (4.72,-2.28);
\draw[AprimeK,preaction={draw=white,line width=3.5pt}] (5.28,-1.28) -- (5.72,-1.72);
\draw[AprimeK,preaction={draw=white,line width=3.5pt}] (6.28,-2.72) -- (6.72,-2.28);
\draw[AprimeEight,preaction={draw=white,line width=3.5pt}] (7.28,-6.72) -- (7.72,-6.28);
\draw[AprimeK,preaction={draw=white,line width=3.5pt}] (8.28,-6.72) -- (8.72,-6.28);
\draw[AprimeSky,preaction={draw=white,line width=3.5pt}] (9.28,-3.72) -- (9.72,-3.28);
\draw[AprimeSky,preaction={draw=white,line width=3.5pt}] (10.28,-3.72) -- (10.72,-3.28);
\draw[AprimeSky,preaction={draw=white,line width=3.5pt}] (11.28,-4.72) -- (11.72,-4.28);
\draw[AprimeSky,preaction={draw=white,line width=3.5pt}] (12.28,-3.28) -- (12.72,-3.72);
\draw[AprimeSky,preaction={draw=white,line width=3.5pt}] (13.28,-5.28) -- (13.72,-5.72);
\draw[AprimeSky,preaction={draw=white,line width=3.5pt}] (14.28,-4.72) -- (14.72,-4.28);
\draw[AprimeSky,preaction={draw=white,line width=3.5pt}] (15.28,-5.28) -- (15.72,-5.72);
\draw[AprimeNine,preaction={draw=white,line width=3.5pt}] (16.28,-7.72) -- (16.72,-7.28);
\draw[AprimeEight,preaction={draw=white,line width=3.5pt}] (17.28,-7.72) -- (17.72,-7.28);
\draw[AprimeTen,preaction={draw=white,line width=3.5pt}] (18.28,-8.72) -- (18.72,-8.28);
\draw[AprimeTen,preaction={draw=white,line width=3.5pt}] (19.28,-7.72) -- (19.72,-7.28);
\draw[AprimeTen,preaction={draw=white,line width=3.5pt}] (20.28,-6.72) -- (20.72,-6.28);
\draw[AprimeTen,preaction={draw=white,line width=3.5pt}] (21.28,-5.72) -- (21.72,-5.28);
\draw[AprimeTen,preaction={draw=white,line width=3.5pt}] (22.28,-4.72) -- (22.72,-4.28);
\draw[AprimeTen,preaction={draw=white,line width=3.5pt}] (23.28,-3.72) -- (23.72,-3.28);
\draw[AprimeTen,preaction={draw=white,line width=3.5pt}] (24.28,-2.72) -- (24.72,-2.28);
\draw[AprimeTen,preaction={draw=white,line width=3.5pt}] (25.28,-1.72) -- (25.72,-1.28);
\draw[AprimeTen,preaction={draw=white,line width=3.5pt}] (26.28,-0.72) -- (26.72,-0.28);
\draw[AprimeK,preaction={draw=white,line width=3.5pt}] (27.28,-0.72) -- (27.72,-0.28);
\draw[AprimeK,preaction={draw=white,line width=3.5pt}] (28.28,-1.72) -- (28.72,-1.28);
\draw[AprimeK,preaction={draw=white,line width=3.5pt}] (29.28,-2.72) -- (29.72,-2.28);
\draw[AprimeK,preaction={draw=white,line width=3.5pt}] (30.28,-3.72) -- (30.72,-3.28);
\draw[AprimeK,preaction={draw=white,line width=3.5pt}] (31.28,-4.72) -- (31.72,-4.28);
\draw[AprimeK,preaction={draw=white,line width=3.5pt}] (32.28,-5.72) -- (32.72,-5.28);
\draw[AprimeK,preaction={draw=white,line width=3.5pt}] (33.28,-6.72) -- (33.72,-6.28);
\draw[AprimeEight,preaction={draw=white,line width=3.5pt}] (34.28,-7.72) -- (34.72,-7.28);
\draw[AprimeNine,preaction={draw=white,line width=3.5pt}] (35.28,-8.72) -- (35.72,-8.28);
\node[anchor=east,font=\scriptsize,text=AprimeK] at (-.23,0) {1};
\node[anchor=east,font=\scriptsize,text=AprimeK] at (-.23,-1) {2};
\node[anchor=east,font=\scriptsize,text=AprimeK] at (-.23,-2) {3};
\node[anchor=east,font=\scriptsize,text=AprimeK] at (-.23,-3) {4};
\node[anchor=east,font=\scriptsize,text=AprimeK] at (-.23,-4) {5};
\node[anchor=east,font=\scriptsize,text=AprimeK] at (-.23,-5) {6};
\node[anchor=east,font=\scriptsize,text=AprimeK] at (-.23,-6) {7};
\node[anchor=east,font=\scriptsize,text=AprimeEight] at (-.23,-7) {8};
\node[anchor=east,font=\scriptsize,text=AprimeNine] at (-.23,-8) {9};
\node[anchor=east,font=\scriptsize,text=AprimeTen] at (-.23,-9) {10};
\foreach \a/\b/\lab in {0/7/u,7/9/\sigma_7^2,9/16/v,16/18/\sigma_8^2,18/36/D}{
  \draw[gray,line width=.4pt] (\a+.12,.7)--(\b-.12,.7);
  \node[anchor=south] at ({(\a+\b)/2},.75) {$\lab$};}
\end{tikzpicture}}
\par\smallskip
{\color{AprimeK}\rule[.3ex]{1.4em}{1.7pt}}\enspace $K$\qquad {\color{AprimeSky}\rule[.3ex]{1.4em}{1.7pt}}\enspace $K$ in $v$\qquad {\color{AprimeEight}\rule[.3ex]{1.4em}{1.7pt}}\enspace $A_8$\qquad {\color{AprimeNine}\rule[.3ex]{1.4em}{1.7pt}}\enspace $A_9$\qquad {\color{AprimeTen}\rule[.3ex]{1.4em}{1.7pt}}\enspace $A_{10}$
\end{center}
\endgroup
\end{minipage}
\par\smallskip

The closure identifies the left and right endpoints at equal levels.
The first seven strands form one component $K$, and strands $8,9,10$
close individually to $A_8,A_9,A_{10}$. Deleting the last three
strands leaves the word $uv$. On the first four strands, the closure
of $u$ is the stevedore knot $6_1$ \cite{KnotAtlasStevedore}. On the
last four of the seven remaining strands, $v$ is the mirror word with
indices shifted by three. The two blocks share the fourth strand, so
the closure is the connected sum $K=6_1\#(-6_1)$, with $-6_1$
denoting the reversed mirror of $6_1$.

Seifert-framed $+1/2$ surgery on $K$ gives
$N_0=\partial C(2,1;-2)$ \cite[proof of Proposition~2.1 and Figure~2]{AuR}.
Let $K^*$ denote the surgery core. The link
\[
                   L=K^*\cup A_8\cup A_9\cup A_{10}\subset N_0
\]
has exterior diffeomorphic to the exterior of $\widehat B$.
Removing a neighborhood of $K^*$ from the surgery solid torus
leaves a torus collar.

The exterior of $\widehat B$ admits a complete hyperbolic structure
with trivial isometry group. SnapPy supplies a candidate ideal
triangulation with 48 tetrahedra. Exact row reduction selects 44 edge
equations and the four meridian equations from the logarithmic gluing
system. An interval Krawczyk test certifies a solution of the selected
equations with all shape parameters in the upper half-plane. The
Neumann--Zagier reduction establishes completeness from the selected
equations \cite[\S\S2.4, 3]{HIKMOT}. For horospherical cross sections
with each cusp area normalized to $1$, the interval upper bounds for
all 96 face tilts are less than $-0.00045$. The tilt criterion implies
canonicity of the triangulation \cite[\S3]{DHL}. The enumeration of
combinatorial automorphisms gives only the identity, so the full
isometry group is trivial.

Give each component of $L$ the Seifert zero framing in $N_0$.
Gluing a copy of $E(J)$ to each of the four boundary tori of the
exterior of $L$, with meridian and framed longitude interchanged,
gives $N_1$.

\section{Gluing the contractible pieces}\label{sec:glue}
All gluings use collars, with corners rounded. For a homotopy
four-sphere $\Sigma$, van Kampen and excision give
$\pi_1(\Sigma^\circ)=1$ and
$\widetilde H_*(\Sigma^\circ;\Z)=0$. Hence $\Sigma^\circ$ is
contractible. Relative topological classification gives a
homeomorphism $\Sigma^\circ\to B^4$ \cite{Freedman,MS}. A diffeomorphism
$\Sigma^\circ\to B^4$ extends over the caps \cite{Cerf}. Conversely,
a parametrized ball in the standard $S^4$ is isotopic to a round ball
by shrinking the ball into a coordinate chart and moving the oriented frame.
The complement of the parametrized ball is therefore a standard ball.

\begin{proof}[Proof of Theorem~\ref{thm:four}]
The contractible manifolds $B^4$ and $\Sigma^\circ$ have identified
outer boundaries $S^3$. The relative cork theorem
\cite[Theorem~1.16]{MS} gives a tightly embedded simple involutory
cork $(W,h)$ in $\Int B^4$. Put $M=\partial W$ and
$F=B^4\setminus\Int W$. With gluing maps written on the $W$ side,
\begin{equation}\label{eq:twist}
 W\cup_{\id} F\cong B^4,\qquad W\cup_h F\cong\Sigma^\circ .
\end{equation}
Since $\Sigma^\circ$ is exotic, \eqref{eq:twist} precludes a smooth
extension of $h$ over $W$. Boundary-relative topological classification
of contractible four-manifolds gives a homeomorphic extension
$W\to W$ of $h$ \cite{Freedman,MS}.

For $Y\colon M\to N$ and the right inverse $Y'\colon N\to M$ from
Lemma~\ref{lem:boundary}, put
\[
  V_0=W\cup_{\id}Y,\qquad V_1=W\cup_h Y .
\]
The Akbulut--Ruberman construction gives $V_j\simeq W$ for $j=0,1$.
The topological extension of $h$ gives a homeomorphism $V_0\to V_1$
relative to $N$. By chirality of $N$, a diffeomorphism $V_0\to V_1$
would preserve orientation. By Lemma~\ref{lem:boundary}, the inverse
of the boundary map extends over $Y\subset V_1$. Composition with
the extension makes the boundary restriction equal to $\id_N$. Attaching $Y'$ and cancelling the product
collar $Y\cup_N Y'$ would extend $h$ smoothly over $W$, contradicting
\eqref{eq:twist}.

For $G=(-W)^\circ$, set
\begin{equation}\label{eq:exteriors}
  P_0=Y'\cup_M G,\qquad P_1=Y'\cup_M F .
\end{equation}
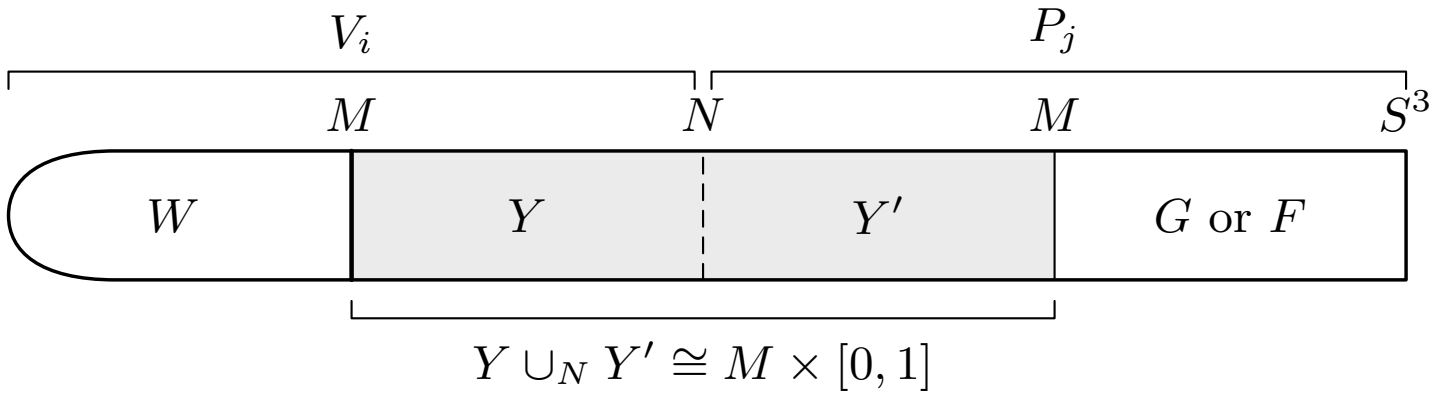
\begin{figure}[htbp]
\centering
\begin{tikzpicture}[x=9.3mm,y=8.2mm,font=\small,line cap=round,line join=round]
  \fill[black!8] (2.5,-.52) rectangle (7.5,.52);
  \draw[line width=.65pt]
    (10,.52) -- (.82,.52)
    .. controls (.28,.52) and (.06,.29) .. (.06,0)
    .. controls (.06,-.29) and (.28,-.52) .. (.82,-.52)
    -- (10,-.52) -- cycle;
  \draw[line width=.85pt] (2.5,-.52) -- (2.5,.52);
  \draw[densely dashed] (5,-.52) -- (5,.52);
  \draw (7.5,-.52) -- (7.5,.52);
  \node at (1.23,0) {$W$};
  \node at (3.75,0) {$Y$};
  \node at (6.25,0) {$Y'$};
  \node at (8.75,0) {$G$ or $F$};
  \node[above] at (2.5,.53) {$M$};
  \node[above] at (5,.53) {$N$};
  \node[above] at (7.5,.53) {$M$};
  \node[above] at (10,.53) {$S^3$};
  \draw[thin] (.06,1.02) -- (.06,1.16) -- (4.94,1.16) -- (4.94,1.02);
  \draw[thin] (5.06,1.02) -- (5.06,1.16) -- (10,1.16) -- (10,1.02);
  \node[above] at (2.5,1.16) {$V_i$};
  \node[above] at (7.5,1.16) {$P_j$};
  \draw[thin] (2.5,-.69) -- (2.5,-.83) -- (7.5,-.83) -- (7.5,-.69);
  \node[below] at (5,-.86) {$Y\cup_NY'\cong M\times[0,1]$};
\end{tikzpicture}
\caption{The decomposition of $V_i\cup_NP_j$. The first seam carries
$\id$ for $V_0$ and $h$ for $V_1$. The last piece is $G$ for $P_0$
and $F$ for $P_1$. The shaded region is a product collar.}
\label{fig:cork-gluing}
\end{figure}

Cancellation of the product collar $Y\cup_NY'$ in
Figure~\ref{fig:cork-gluing} reduces the gluings $V_i\cup_NP_1$ to
\eqref{eq:twist}. The gluings $V_i\cup_NP_0$ are punctures of the
doubles $W\cup_{\id}(-W)$ and $W\cup_h(-W)$, both standard by
simplicity \cite[Definition~1.3]{MS}.

Put $\widehat F=F\cup_{S^3}B^4$. Tightness gives a surjection
$\pi_1(S^3)\to\pi_1(F)$ \cite[Remark~1.9]{MS}, so
$\pi_1(\widehat F)=1$. Since $\widehat F$ is the exterior of $W$ in the
double of $B^4$, Alexander duality gives
$\widetilde H_*(\widehat F;\Z)=0$. Thus $\widehat F$ and $-W$ are
contractible with common marked boundary $-M$. Relative topological
classification gives a homeomorphism $\widehat F\to -W$ extending
$\id_{-M}$ (see the footnote to \cite[Theorem~1.16]{MS}). Applying
the classification off a common boundary collar and extending by the
identity gives a homeomorphism equal to the identity on the collar.
An isotopy fixed near $-M$ carries the capping ball in $\widehat F$
to a small coordinate ball in the collar. Puncturing at corresponding
balls gives a homeomorphism $F\to G$ relative to both ends, with the
induced outgoing markings. Extension by $\id_{Y'}$ gives a
homeomorphism $P_1\to P_0$ relative to both ends.

Both $F$ and $G$ are punctured contractible manifolds, so the
inclusion of either boundary component into $F$ or $G$ induces
an isomorphism on integral homology. Composition with the integral
homology cobordism $Y'$ of Lemma~\ref{lem:boundary} gives the
corresponding isomorphisms for $P_j$. By chirality of $N$, the
restriction of an end-preserving diffeomorphism $P_0\to P_1$ to the
incoming end would preserve orientation. The boundary extension
property would give a diffeomorphism $V_1\cup_N P_0\to V_1\cup_N P_1$,
contrary to $V_1\cup_NP_0\cong B^4$ and
$V_1\cup_NP_1\cong\Sigma^\circ$.
\end{proof}

\begin{proof}[Proof of Corollary~\ref{cor:equiv}]
Capping a prescribed exotic ball $B$ by a standard ball gives a
simply connected homology four-sphere by van Kampen and
Mayer--Vietoris, hence a homotopy four-sphere. By the isotopy of
parametrized balls, a coordinate puncture of $B\cup_{S^3}B^4$ is
diffeomorphic to $B$. Hence $B\cup_{S^3}B^4$ is exotic.
Theorem~\ref{thm:four} realizes $B$ in the fourth entry. Conversely,
capping the exotic fourth entry produces an exotic homotopy
four-sphere.
\end{proof}

\subsection*{Annuli from the marked boundary curve}
Let $(W,\tau)$ be the Akbulut cork~\cite[pp.~1--2]{AkCorks}.
Write $M=\partial W$ and let $\gamma\subset M$ be the curve
in~\cite[Figure~1]{AR}. Consider annuli
from the marked curve $\gamma$ to knots $K\subset S^3$ on the outer
boundary. A homology cobordism is \emph{ribbon} from a specified end
if a handle decomposition relative to the specified end uses only
$1$- and $2$-handles. For a cobordism of knot exteriors, the relative
handle decomposition preserves the product structure on the vertical
torus boundary.

\begin{proposition}\label{prop:mazur-annulus}
Let $F$ be a smooth integral homology cobordism from $M$ to $S^3$, and let $A\subset F$ be a smoothly and properly embedded annulus from $\gamma$ to a nontrivial knot $K\subset S^3$. Then the exterior of $A$ is ribbon in neither direction.
\end{proposition}

\begin{proof}
Write $X=F\setminus\Int\nu A$ and $E_J$ for the exterior of
$J=\gamma,K$. Since $\nu A$ and the vertical boundary of $\nu A$
are products over the interval, relative Mayer--Vietoris for
$F=X\cup\nu A$ gives $H_*(X,E_J;\Z)=0$ for $J=\gamma,K$.
The kernel of $H_1(\partial E_J;\Z)\to H_1(X;\Z)$ is generated
by the Seifert longitude of $J$. Hence the product on the vertical
boundary identifies the longitude slopes and the meridian slopes.
Filling along either slope attaches a product of a solid torus and
an interval. The attachment preserves a relative ribbon handle
decomposition, and Mayer--Vietoris gives an integral homology
cobordism after filling.

For a ribbon homology cobordism, the incoming boundary inclusion
induces an injection on fundamental groups, and the outgoing
boundary inclusion induces a surjection on fundamental groups
\cite[Theorem~1.14]{DLVW}. If $X$ is ribbon from $E_\gamma$ to $E_K$,
meridional filling recovers $F$ as a ribbon homology cobordism from
$M$ to $S^3$. The maps $\pi_1(M)\to\pi_1(F)$ and
$\pi_1(S^3)\to\pi_1(F)$ would then give
$\pi_1(M)=\pi_1(F)=1$. By the three-dimensional Poincar\'e theorem,
$M\cong S^3$. Hence $\tau$ would be isotopic to $\id_M$ \cite{Cerf}
and would extend over $W$ by a collar isotopy, contrary to the cork
property.

For the reverse direction, write $Y_0(J)$ for zero-surgery on a knot
$J\subset Y$. In \cite[Figure~1]{AR}, $\tau(\gamma)$ is the belt
circle of the unique $2$-handle of $W$. Surgery on $\tau(\gamma)$
reversing the $2$-handle attachment gives $S^1\times S^2$.
The surgery slope is the Seifert longitude because $M$ is an
integral homology sphere and $b_1(S^1\times S^2)=1$. Applying
$\tau$ gives $M_0(\gamma)\cong S^1\times S^2$. If $X$ were ribbon
from $E_K$ to $E_\gamma$, longitudinal filling would give a ribbon
homology cobordism from $S^3_0(K)$ to $S^1\times S^2$. Consequently,
$\pi_1(S^3_0(K))$ embeds in a quotient of $\Z$. Since
$H_1(S^3_0(K);\Z)\cong\Z$, the group $\pi_1(S^3_0(K))$ is infinite
cyclic. The classification of closed orientable three-manifolds
with infinite cyclic fundamental group gives
$S^3_0(K)\cong S^1\times S^2$. Gabai's Property~R theorem
\cite{GabaiR} then implies $K$ is the unknot.
\end{proof}

Choose a smooth disk $D\subset -W$ bounded by $\tau(\gamma)$
\cite[Remark~4.4]{AR}, and remove a coordinate ball $B$ meeting the
interior of $D$ in a standard disk. Equip
$F_\tau=(-W)\setminus\Int B$ with incoming marking $\tau$ and
identify the spherical end of $F_\tau$ with $S^3$. Under the
incoming marking, $\gamma$ corresponds to $\tau(\gamma)$ on
$\partial(-W)$.

Akbulut used the punctured twisted double to show that the knot at
the cone point of a putative PL disk is smoothly slice
\cite[proof of Theorem~1]{AkZeeman}. Here the incoming marking
\(\tau\) allows us to cap the annulus in the punctured ordinary double.

\begin{proposition}\label{prop:mazur-endpoints}
A knot \(K\subset S^3\) can be joined to the marked curve \(\gamma\) by a smooth properly embedded annulus in \(F_\tau\) if and only if \(K\) is smoothly slice in the standard \(B^4\).
\end{proposition}

\begin{proof}
Given an annulus from the marked $\gamma$ to $K$, attach $W$ by the
identity on the underlying boundaries. The incoming circle
$\tau(\gamma)$ bounds a smooth disk in $W$. Capping the annulus by the
disk in $W$ and rounding the corner gives a slice disk for $K$ in
\[
  W\cup_{\id}\bigl((-W)\setminus\operatorname{int}B\bigr)
    =\bigl(W\cup_{\id}(-W)\bigr)\setminus\operatorname{int}B
    \cong B^4.
\]
By \cite[Lemma~2.6]{AkYasui}, the ordinary double is standard.
The puncture uses the parametrized coordinate ball $B$.

Conversely, puncturing $D$ gives an annulus in $F_\tau$ from the
marked $\gamma$ to the unknot. If $K$ is smoothly slice, puncturing a
smooth slice disk for $K$ at an interior point gives a concordance
in $S^3\times I$ from the unknot to $K$. Attach the concordance
along the outgoing collar of $F_\tau$.
\end{proof}

\begin{example}\label{ex:mazur-square-knot}
The square knot is the connected sum of the right-handed and
left-handed trefoils and is a nontrivial ribbon knot. Puncturing a
ribbon disk for the square knot gives the outgoing concordance in
the proof of Proposition~\ref{prop:mazur-endpoints}. Gluing $W$ to
$F_\tau$ by the incoming marking $\tau$ gives a puncture of the
\emph{twisted} double $W\cup_\tau(-W)$. The twisted double is
standard by \cite[Lemma~2.6]{AkYasui}. The annulus has a nontrivial
slice endpoint, and Proposition~\ref{prop:mazur-annulus} excludes
ribbon structures on the annulus exterior in both directions.
\end{example}

With the identity marking on $(-W)\setminus\Int B$, a smooth
annulus from $\gamma$ to $K\subset S^3$ would extend along the cone
on $K$ in $B$ to a PL embedded disk bounded by $\gamma$ in $-W$,
contrary to \cite[Remark~4.4]{AR}. With the marking $\tau$,
Proposition~\ref{prop:mazur-endpoints} characterizes the allowable
endpoints as the smoothly slice knots. Puncturing the ordinary and
twisted doubles realizes the identity marking and $\tau$,
respectively, by exteriors of $W$ in the standard four-ball.

\begin{corollary}\label{cor:mazur-variable}
A knot \(K\subset S^3\) is joined to \(\gamma\) by a smooth properly embedded annulus in some marked integral homology cobordism from \(M\) to \(S^3\) if and only if \(K\) bounds a smooth disk in an integral homology four-ball with boundary \(S^3\).
\end{corollary}

\begin{proof}
Let $\iota\colon M\to\partial_{\rm in}F$ be the incoming marking
of the homology cobordism $F$. In $W\cup_{\iota\circ\tau}F$, the disk
in $W$ bounded by $\tau(\gamma)$ caps the annulus along
$\iota(\gamma)$ because $\tau^2=\id_M$. The resulting disk has
boundary $K$. By excision,
\[
 H_*(W\cup_{\iota\circ\tau}F,W;\Z)
 \cong H_*(F,\partial_{\rm in}F;\Z)=0.
\]
Hence $W\cup_{\iota\circ\tau}F$ is an integral homology four-ball.

Conversely, suppose $K$ bounds a smooth disk in an integral homology
four-ball. Remove a coordinate ball meeting the interior of the disk
in a standard disk. The puncture gives a homology cobordism from
$S^3$ to $S^3$ containing an annulus from the unknot to $K$.
Composing the annuli along the unknot gives an annulus from
$\gamma$ to $K$ in the composite homology cobordism with $F_\tau$.
\end{proof}

The nonslice endpoints represent precisely the nonzero elements of
$\ker(\mathcal C\to\mathcal C_{\Z})$. The group $\mathcal C$ is the
smooth knot concordance group. The group $\mathcal C_{\Z}$ uses the same
knots modulo concordance in integral homology cobordisms \cite{HLL}.
For a nonslice endpoint, Proposition~\ref{prop:mazur-annulus} rules out
ribbon structures on the annulus exterior in both directions. If $F$
is the exterior of an embedded copy of $W$ in the standard $B^4$,
van Kampen applied to $B^4=W\cup_{\iota}F$ shows that the image of
$\pi_1(M)$ normally generates $\pi_1(F)$. Precomposition with
$\tau$ preserves the image, so
$\pi_1(W\cup_{\iota\circ\tau}F)=1$. The union
$W\cup_{\iota\circ\tau}F$ is then a homotopy four-ball with boundary
$S^3$, hence a topological four-ball by the capping argument above.
An endpoint knot $K$ nonslice in the standard $B^4$ would bound a
smooth disk in $W\cup_{\iota\circ\tau}F$. Such a disk would distinguish
the smooth structure of $W\cup_{\iota\circ\tau}F$ from the standard
smooth structure on $B^4$. The existence of a nonslice endpoint
for an exterior $F$ of $W$ in the standard $B^4$ remains open.

\section{Prescribed gluings and infinite families of fillings}\label{sec:gluings}
The construction begins with a finite array of prescribed homotopy
spheres. Combining the finite gluings with the cork twists of
Section~\ref{sec:standard} produces infinitely many fillings for each row
and column.

\subsection{Finite gluing tables and embeddings in the four-sphere}\label{sec:arrays}

\begin{proof}[Proof of Theorem~\ref{thm:array}]
For each position $(a,b)$, construct a contractible manifold $W_{ab}$, a
boundary diffeomorphism $h_{ab}$, and two contractible caps
$D_{ab}^0,D_{ab}^1$ with the common marked boundary $-\partial W_{ab}$.
The closed gluings satisfy
\begin{equation}\label{eq:cell}
 W_{ab}\cup_{h_{ab}^{\epsilon}}D_{ab}^{\delta}\ \cong \begin{cases}
  \Sigma_{ab},& \epsilon=\delta=1,\\
  S^4,&\text{otherwise},
 \end{cases}
 \qquad \epsilon,\delta\in\{0,1\}.
\end{equation}
For an exotic entry, use the tight simple involutory cork
$(W_{ab},h_{ab})$ from the proof of Theorem~\ref{thm:four}, with the outgoing marking
chosen for the prescribed orientation. Set $D_{ab}^0=-W_{ab}$ and take
$D_{ab}^1$ to be the exterior of $W_{ab}$ in the capped $B^4$. Simplicity
gives the standard doubles. The relative cork theorem gives
$W_{ab}\cup_{h_{ab}}D_{ab}^1\cong\Sigma_{ab}$
\cite[Theorem~1.16]{MS}. Section~\ref{sec:glue} gives the contractibility
of $D_{ab}^0,D_{ab}^1$ and a homeomorphism between the caps relative to
$-\partial W_{ab}$. The diffeomorphism $h_{ab}$ extends to a homeomorphism
of $W_{ab}$. For a standard entry, use oriented standard balls and set
$h_{ab}=\id$.

Choose a tree on the $rs$ positions. Form the boundary sum $W$ of the
$W_{ab}$ along the edges of the tree and set $M=\partial W$. At each
vertex, choose a disjoint parametrized boundary ball for every incident
edge. Shrink the attaching balls and move the centers and oriented
frames. Isotopy extension then gives a representative of $h_{ab}$ equal
to the identity near the attaching balls. The boundary isotopy preserves
\eqref{eq:cell} and the existence of a homeomorphic extension over
$W_{ab}$.

On the summands from row $i$, define $\phi_i$ by $h_{ab}$. On the
remaining summands, define $\phi_i$ by the identity. Product extensions
in collars allow the homeomorphic extensions over the $W_{ab}$ to extend
by the identity across the joining handles. Form $C_j$ along the same
tree using $D_{ab}^1$ in column $j$ and $D_{ab}^0$ on the remaining
vertices. Matching the attaching balls with opposite boundary
orientations marks $\partial C_j$ by $-M$. Each boundary sum is
homotopy equivalent to the tree and hence contractible. The
collar-preserving homeomorphisms of the caps identify all $C_j$ relative
to $M$.

Set $[a=i]=1$ for $a=i$ and $[a=i]=0$ for $a\ne i$. Define $[b=j]$
by the same convention. The gluing along $M$ gives
\begin{equation}\label{eq:arrayfactor}
 W\cup_{\phi_i}C_j\ \cong \mathop{\#}_{a,b}\bigl(W_{ab}\cup_{h_{ab}^{[a=i]}}D_{ab}^{[b=j]}\bigr)
 \ \cong\ \Sigma_{ij}.
\end{equation}
At each edge, the two joining handles $I\times D^3$ meet along
$I\times S^2$ and form a neck $I\times S^3$. Cutting and capping the
necks gives the first identification in \eqref{eq:arrayfactor}.
The pair of exponents $([a=i],[b=j])=(1,1)$ occurs precisely at
$(a,b)=(i,j)$, so \eqref{eq:cell} gives the second identification.

Apply Lemma~\ref{lem:boundary} to $M$ and denote the resulting cobordisms
by $Y\colon M\to N$ and $Y'\colon N\to M$. Choose a small coordinate
ball in a common product collar of the $C_j$. The homeomorphisms
relative to $M$ identify the chosen balls by the identity. Set
\[
 V_i=W\cup_{\phi_i}Y,\qquad
 P_j=Y'\cup_M C_j^\circ,\qquad E_j=Y'\cup_M C_j.
\]
The two fundamental group isomorphisms at $M$ in
Lemma~\ref{lem:boundary} give $\pi_1(V_i)=\pi_1(E_j)=1$ by van Kampen.
The homology cobordism property gives acyclicity. Thus $V_i$ and $E_j$
are contractible. Puncturing $C_j$ and composing with $Y'$ gives the
homology cobordism $P_j$. The extensions of $\phi_i$ identify the $V_i$
relative to $N$. The collar-preserving homeomorphisms of the $C_j$
identify the $P_j$ relative to both ends. Cancelling $Y\cup_NY'$
gives $V_i\cup_N E_j\cong\Sigma_{ij}$ by \eqref{eq:arrayfactor}.
Removing the chosen ball gives the corresponding punctured gluing.

Every orientation-preserving self-diffeomorphism of $N$ extends
across $Y$ fixing $M$ and hence extends across each $V_i$. Thus the
gluing formulas hold for every orientation-compatible identification.
A diffeomorphism $V_i\to V_k$ preserves orientation by
Lemma~\ref{lem:boundary}. Compose the diffeomorphism with a
self-diffeomorphism of $V_k$ to make the restriction to $N$ the identity.
Capping by each $E_j$ gives equality of the oriented entries in rows
$i,k$.

A diffeomorphism $E_j\to E_\ell$ also preserves orientation. The
restriction to $N$ extends over every $V_i$, giving equality of the
oriented entries in columns $j,\ell$. A diffeomorphism $P_j\to P_\ell$
preserves the ends since $N\not\cong S^3$. The restriction to $S^3$
extends across the cap \cite{Cerf}, inducing $E_j\cong E_\ell$.
\end{proof}

\begin{proof}[Proof of Theorem~\ref{thm:embeddings}]
Apply Theorem~\ref{thm:array} to a $2m\times2m$ array with standard
diagonal and $\Sigma$ off the diagonal. Distinctness of the rows and
columns gives pairwise nondiffeomorphism within each of the three
families $(V_i),(P_i),(E_i)$. Each diagonal gluing embeds $N$ in a fixed
standard ball and caps to $S^4=V_i\cup_NE_i$.

Identify the diagonal fillings with $B^4$ relative to the outgoing
markings \cite{Cerf}. The relative homeomorphisms on the $V_i$ and $P_i$
agree along $N$ and combine to give a homeomorphism of $B^4$ fixed on
$S^3$ between the parametrized embeddings. The Alexander trick gives
the required isotopy on $B^4$. Extension by the identity on the
complementary ball gives the ambient isotopy on $S^4$.

Cutting along the $i$th image gives $V_i\sqcup E_i$. An unordered pair
$\{[V_i],[E_i]\}$ of unoriented types occurs at most twice since the
$[V_i]$ are distinct. Retain $m$ distinct pairs. The off-diagonal gluings
between the retained pairs give $\Sigma^\circ$.
\end{proof}

\subsection{Infinitely many fillings of a fixed homology sphere}\label{sec:infinite}

\begin{proof}[Proof of Theorem~\ref{thm:repeated}]
Use the cork $(C,g)$ with fixed exterior $F$ and the closed manifolds
$X_k$ of \eqref{eq:inftests}.

Adjoin a zeroth row and column of standard spheres and apply the closed
form of Theorem~\ref{thm:array}. Denote the resulting pieces by $A_a,B_b$,
with boundaries $L,-L$, respectively. In particular,
\[
                A_a\cup_L B_0\cong S^4,\qquad A_0\cup_L B_b\cong S^4.
\]
Capping the relative homeomorphisms of the punctured exteriors identifies
the $B_b$ relative to $L$. For the one-entry array $(S^4)$, choose
$A_0=A_1=B^4$ and $B_0=B_1=-B^4$ directly, with $L=S^3$ and the
standard boundary markings. The resulting construction specializes
to Section~\ref{sec:standard} up to the choice of exponents.

Use corresponding parametrized attaching balls for the boundary sums.
Isotope $g$ to the identity near the attaching ball in $\partial C$.
The boundary isotopy preserves the diffeomorphism types in
\eqref{eq:inftests}. Set $M=L\mathbin{\#}\partial C$. Define $t$ by the
identity on the $L$ summand and by $g$ on the $\partial C$ summand.
Lemma~\ref{lem:boundary} supplies $Y\colon M\to N$ and
$Y'\colon N\to M$ with $Y\cup_NY'\cong M\times I$ relative to the two
copies of $M$. For an array with $r$ rows and $s$ columns, set
$u(a,n)=rn+a$ and $v(b,m)=sm+b$, with $1\le a\le r$, $1\le b\le s$.
Define
\[
\begin{split}
 V_{a,n}&=(A_a\mathbin{\natural} C)\cup_{t^{u(a,n)}}Y,\\
 E_{b,m}&=Y'\cup_{t^{-v(b,m)}}(B_b\mathbin{\natural}(-C)).
\end{split}
\]
The symbol $\natural$ denotes boundary connected sum. The boundary
sums $A_a\mathbin{\natural} C$ and $B_b\mathbin{\natural}(-C)$ are
contractible. Lemma~\ref{lem:boundary}, van Kampen, and the homology
cobordism property give contractibility of $V_{a,n}$ and $E_{b,m}$. The
powers of $g$ extend to homeomorphisms of $C$. Product extensions in
collars and the relative homeomorphisms of the finite families give the
relative homeomorphisms within the families $V_{a,n}$ and $E_{b,m}$.

For the marked gluing, cancel $Y\cup_NY'$ and cut the neck of the
boundary sum as in \eqref{eq:arrayfactor}. With $u=u(a,n)$ and
$v=v(b,m)$, the result is
\[
 V_{a,n}\cup_N E_{b,m}
  \cong (A_a\cup_L B_b)\mathbin{\#}
                   \bigl(C\cup_{g^{u-v}}(-C)\bigr)
  \cong \Sigma_{ab}.
\]
Every orientation-preserving self-diffeomorphism of $N$ extends over
$Y$ fixing $M$ and hence extends over $V_{a,n}$. The formula therefore holds for every
orientation-compatible identification.

For the inner pieces, use the fixed cap
\[
                         R=Y'\cup_{\id}(B_0\mathbin{\natural} F).
\]
The boundary-sum calculation gives
$V_{a,n}\cup_N R\cong X_{u(a,n)}$. A diffeomorphism between inner pieces
preserves orientation by chirality of $N$. Correct the boundary map by
a self-diffeomorphism of the target and attach $R$.
Equation~\eqref{eq:inftests} determines $u(a,n)$ and hence $(a,n)$,
including for repeated rows.

For the outer pieces, use the fixed cap
$T=(A_0\mathbin{\natural}(-F))\cup_{\id}Y$. The extension property of
$Y$ allows changes of the boundary marking of $T$ at $N$. The finite
pieces satisfy $A_0\cup_L B_b\cong S^4$. Reversing the order of the
gluing along $\partial C$ gives
\[
 T\cup_N E_{b,m}\cong (-F)\cup_{g^{-v(b,m)}}(-C)\cong -X_{v(b,m)}.
\]
An orientation-preserving diffeomorphism between outer pieces, after
correction of the boundary map on $T$, thus gives equality of the
corresponding values of $v(b,m)$ by \eqref{eq:inftests}. Chirality of
$N$ ensures orientation preservation for any diffeomorphism between
outer pieces. Hence the pieces in each family are pairwise
nondiffeomorphic even after forgetting the boundary markings.
\end{proof}

For the square array following Theorem~\ref{thm:repeated}, adjoin a
standard row and column. The resulting caps give $S^4$ for every piece
on the opposite side. The argument of Theorem~\ref{thm:fixedinfinite}
then distinguishes the classes in each family modulo units. Puncture
the diagonal entries as in Theorem~\ref{thm:embeddings}. Visit the
diagonal positions cyclically. At each visit, retain an index at the
current position with an unordered pair of classes modulo units distinct
from all previously retained pairs. Each unordered pair occurs for at
most two indices because the inner classes are distinct. Thus only
finitely many indices are excluded at each visit. Every diagonal
position is visited infinitely often, and the retained embeddings
satisfy the prescribed gluing formulas.

\subsection{Recovering the summands of a filling}
\begin{proof}[Proof of Corollary~\ref{cor:recover}]
Use Gompf's embedding of the cork $C=C(2,1;-2)$ in the twice blown-up
$E(2)$ from \cite[Proposition~2.1]{AuR}. Choose the generator $g$ so
positive exponents agree with the knot indexing. The closed manifolds
$X_k$ in \eqref{eq:inftests} are obtained from the knot surgeries
$E(2)_{K_k}$ by two blow-ups, with $K_k$ ranging over the twist knots
\cite[Theorem~3.5]{GompfHandles}. In particular, $b_2^+(X_k)=3$. For a
closed oriented four-manifold $Z$ with $b_1=0$ and $b_2^+>1$, let $\mu(Z)$
be the largest absolute value of a zero-dimensional Seiberg--Witten
invariant. Set $\mu(Z)=0$ in the absence of a nonzero invariant in
dimension zero. The value of $\mu(Z)$ is independent of the homology
orientation.

The Seiberg--Witten series of $E(2)$ is $1$. The knot surgery formula
\cite{FS} and the blow-up formula give
\[
 \mu(X_k)=\max_j\bigl|[t^j]\Delta_{K_k}(t)\bigr|.
\]
The knot surgery formula evaluates the symmetrized Alexander polynomial
at the exponential of twice the fiber class. At each blow-up, a basic
class $K$ contributes the same coefficient at $K+e$ and $K-e$, with $e$
the Poincar\'e dual of the exceptional sphere. Independence of the
exceptional and fiber classes prevents cancellation, and all terms have
expected dimension zero. The twist knots $K_k$, $k\ge1$, have genus
at most one and distinct symmetrized Alexander polynomials
\cite[\S2]{Gompf}. The polynomials are supported in degrees $-1,0,1$,
so a uniform bound on $\mu(X_k)$ would allow only finitely many
integral coefficient triples. Hence $\mu(X_k)$ is unbounded for
$k\ge1$. Choose
$0<k_1<k_2<\cdots$ with $\mu(X_{k_j})$ strictly increasing. Replace
$u(a,n),v(b,m)$ by $k_{rn+a},k_{sm+b}$ in Theorem~\ref{thm:repeated}.
All differences of exponents give standard twisted doubles.

For every oriented smooth rational homology four-sphere $S$,
\begin{equation}\label{eq:swpuncture}
                    \mu(X_k\#S)=\mu(X_k).
\end{equation}
Fill $X_k^\circ$ along the round $S^3$ by either $B^4$ or $S^\circ$.
The round metric has positive scalar curvature. Both caps admit
$\operatorname{Spin}^c$ structures. Since $H^2(S^3;\Z)=0$, all
restrictions to $S^3$ give the unique $\operatorname{Spin}^c$ structure
on $S^3$. Thus every $\operatorname{Spin}^c$ structure on $X_k^\circ$
extends across either cap. The vanishing of $H^1(S^3;\Z)$ gives a unique
extension for each pair of restrictions. The first Chern class on
$S^\circ$ is torsion. Consequently, the characteristic square,
signature, Euler characteristic, and expected dimension agree for
$X_k$ and $X_k\#S$. Both caps have $b_1=b_2=0$, and $X_k^\circ,X_k$,
and $X_k\#S$ have $b_2^+=3$. For each structure of expected dimension
zero, Fr{\o}yshov's gluing formula gives equal invariants for compatible
homology orientations \cite[Corollary~14.1.1]{Froyshov}. Every structure
on $X_k$ occurs in the comparison. Torsion in $H^2(S;\Z)$ can give
several extensions with the same invariant. Taking the maximum of the
absolute values gives \eqref{eq:swpuncture}.

Let $R,T$ be the fixed caps in the proof of Theorem~\ref{thm:repeated}.
Define $R_0$ by replacing $F$ with $-C$ in $R$, and define $T_0$ by
replacing $-F$ with $C$ in $T$. The zeroth row and column and the standard
twisted doubles give the four closures below.
\[
 \begin{array}{c|cc}
  \text{piece} & \text{cap } R_0 \text{ or } T_0 & \text{cap } R \text{ or }T\\ \hline
  V_{a,n}\#S & S & X_{k_{rn+a}}\# S\\
  E_{b,m}\#S & S & (-X_{k_{sm+b}})\# S .
 \end{array}
\]
Use the caps $R_0,R$ for $V_{a,n}\#S$ and the caps $T_0,T$ for
$E_{b,m}\#S$. Take the interior connected sums away from $Y,Y'$. A change
of marking extends across $Y$ fixing $M$, hence over the inner piece
$V_{a,n}\#S$ or over the caps $T_0,T$ for $E_{b,m}\#S$. Chirality of $N$
forces a diffeomorphism within each family to preserve orientation.
Capping by $R_0$ or $T_0$ determines $[S]_+$. By \eqref{eq:swpuncture},
$\mu(X_{k_{rn+a}}\#S)$ determines $k_{rn+a}$. For
$(-X_{k_{sm+b}})\#S$, reverse orientation and apply $\mu$ to
$X_{k_{sm+b}}\#(-S)$. Strict increase of $\mu(X_{k_j})$ determines the
indices in both families. Interior sums away from $N$ preserve the
gluing formula. By Mayer--Vietoris and van Kampen, the sum of a
contractible piece with $S$ is a rational homology ball with fundamental
group $\pi_1(S)$. The sum is contractible when $S$ is a homotopy sphere.
\end{proof}

\begin{proof}[Proof of Corollary~\ref{cor:ambient}]
For the one-entry table $(S^4)$ with the selected exponents, realize
the embeddings in the fixed ball of Theorem~\ref{thm:fixedinfinite}.
Replace the complementary standard ball by $\Omega^\circ$. The ambient
topological isotopies extend by the identity on $\Omega^\circ$. The
complementary pieces are $V_n$ and $E_n\#\Omega$.
Corollary~\ref{cor:recover} distinguishes the members of each family.
The gluing formula of Corollary~\ref{cor:recover} with $S=S^4$ and
$T=\Omega$ gives $V_n\cup_N(E_m\#\Omega)\cong\Omega$ for all $n,m$.

Local knotting adds a unit to each complementary piece. For a unit $U$,
the two injections of Corollary~\ref{cor:recover}, applied to summands
$U$ and $\Omega\#U$, respectively, distinguish all indices within either
family modulo units. An unordered pair of classes occurs at most twice.
Retain infinitely many distinct unordered pairs. The retained pairs
remain distinct after independent local knotting.
\end{proof}

For a rational homology four-sphere with fundamental group $\Z/p$, apply
the circle surgery of Kotschick, Morgan and Taubes \cite[p.~121]{KMT}
to $L(p,1)\times S^1$ for $p\ge2$. The resulting manifold is the spin of
$L(p,1)$,
\[
 \Omega_p=(L(p,1)^\circ\times S^1)\cup_{S^2\times S^1}(S^2\times D^2),
\]
with $L(p,1)^\circ$ obtained by removing an open three-ball and with
the product gluing. Van Kampen gives $\pi_1(\Omega_p)=\Z/p$
by quotienting $\pi_1(L(p,1))\times\Z$ by the second factor. The Euler characteristic is $2$,
so Poincar\'e duality and $b_1=0$ give $b_2=0$. For every $p\ge2$,
Corollary~\ref{cor:ambient} gives infinitely many embeddings of the
same $N$ in $\Omega_p$ with outer fundamental group $\Z/p$.

\subsection{Periodic gluings by powers of one boundary map}\label{subsec:periodic}
\begin{proof}[Proof of Theorem~\ref{thm:periodic}]
The manifolds $T_r$ are oriented-homeomorphic to $S^4$ by the topological
four-dimensional Poincar\'e theorem \cite{Freedman}. Apply the finite
cork theorem of Melvin and Schwartz \cite[Theorem~3.1]{MS} to the list
of $T_r$, allowing repeated entries. The theorem gives an order-$m$
cork $(W,h_0)$ in $S^4$ with simply connected exterior $D$ and
\[
                  W\cup_{h_0^k}D\cong T_{k\bmod m} \qquad(k\in\Z).
\]
Prescribing the outer boundary identifications in the punctured version
of the finite cork theorem and then capping fixes the orientations.
Since $W$ is contractible, Alexander duality gives
$\widetilde H_*(D;\Z)=0$. Thus $D$ is contractible.

Use the cork $(C,g)$ and the exterior $F$ of \eqref{eq:inftests}. Choose
a representative $h$ isotopic to $h_0$ on $\partial W$ and equal to the
identity on a neighborhood of the attaching three-ball. Isotope $g$
to the identity near the attaching ball as in Section~\ref{sec:arrays}.
Then $[h]^m=1$ in the mapping class group of $\partial W$. Set
\[
 P=W\natural C,\qquad Q=D\natural(-C),\qquad
 M=\partial W\#\partial C,\qquad f=h\# g.
\]
The map $f$ restricts to the identity on the joining tube. The manifolds
$P,Q$ are contractible. Cutting the neck as in \eqref{eq:arrayfactor}
gives
\[
 P\cup_{f^k}Q\cong (W\cup_{h^k}D)\#(C\cup_{g^k}(-C))
             \cong T_{k\bmod m}.
\]
For the second identification, each $h^k$ is isotopic to $h_0^k$ on
$\partial W$, and a boundary isotopy extends over a collar.

Take the cap $R=D\natural F$. At exponent $mt$, the finite summand
is $T_0=S^4$, so $P\cup_{f^{mt}}R\cong X_{mt}$. An extension of $f^d$
over $P$ for $d\ne0$ would give an extension of $f^{md}$ and hence
$X_{md}\cong X_0$, contrary to \eqref{eq:inftests}. Since a boundary
isotopy extends over a collar, $[f]$ has infinite order.
\end{proof}

For the list of spheres in \eqref{eq:modular}, apply
Lemma~\ref{lem:boundary} to $M$ and denote the resulting homology
cobordisms by $Y\colon M\to N_m$ and $Y'\colon N_m\to M$. Set
\[
                  V_i=P\cup_{f^i}Y,\qquad E_j=Y'\cup_{f^{-j}}Q .
\]
The homology cobordism property gives acyclicity of $V_i,E_j$, and the
fundamental group isomorphisms at $M$ give simple connectivity.
Cancelling the product $Y\cup_{N_m}Y'$ gives
$V_i\cup_{N_m}E_j\cong P\cup_{f^{i-j}}Q$. By Lemma~\ref{lem:boundary},
every orientation-compatible change of marking extends over $Y$ fixing
$M$.

\subsection{A bound for diagonals obtained from a finite array}
The following bound applies to repeated rows and columns and independent
sphere summands in Corollary~\ref{cor:recover}.

\begin{proposition}\label{prop:diagonalbound}
Let $(H_{ab})$ be an $r\times s$ array in a commutative monoid $H$ with
identity $0$. Choose row indices $a_i$, column indices $b_j$, and elements
$u_i,v_j\in H$ for $1\le i,j\le d$. Suppose, for a fixed $\sigma\ne0$,
\[
 u_i+H_{a_i b_j}+v_j =
 \begin{cases}
 0 & i=j,\\
 \sigma & i\ne j .
 \end{cases}
\]
If $d\ge3$, the $a_i$ are all distinct and the $b_j$ are all distinct.
In particular, $d\le\min(r,s)$.
\end{proposition}

\begin{proof}
Suppose $a_i=a_j=a$ for $i\ne j$, and set $w_t=H_{a b_t}+v_t$.
By the diagonal equations $u_i+w_i=u_j+w_j=0$, the elements
$u_i,w_i,u_j,w_j$ are units, with $w_i=-u_i$ and $w_j=-u_j$. The entry
in position $(j,i)$ gives $\sigma=u_j+w_i$, so $\sigma$ is also a unit.
Choose $t\ne i,j$. Then $u_i+w_t=u_j+w_t=\sigma$. Since $u_i$ and
$\sigma$ are units, $w_t$ is a unit. Cancellation gives $u_i=u_j$
and hence $\sigma=u_i+w_i=0$, a contradiction. Applying the row argument
to the transposed array gives distinctness of the column indices.
\end{proof}

The hypothesis $d\ge3$ is sharp for general monoids. In $H=\Z/2$, the
one-entry array $H_{11}=0$ with $u_1=v_1=0$ and $u_2=v_2=1$ gives a
two-by-two table with zero diagonal and $1$ at both off-diagonal entries.

Set $H=\mathcal Q_4$ and $0=[S^4]_+$. Choosing one index from each residue
class attains the bound $m$ in \eqref{eq:modular}. Reindexing, repeating
pieces, and taking independent sums with rational homology spheres
therefore cannot produce a larger exact diagonal from the array in
\eqref{eq:modular}.

\section{Braided surface bundles and Stein fillings}\label{sec:bundles}

\subsection{Bundles embedded in the four-ball}\label{subsec:bundleconstruction}

We recall the braided description of Akhmedov and Park~\cite[\S2]{AP}, using the markings of~\cite[\S2.1]{OAI}. On the pair of pants $Q$, choose the based boundary loops $B,C,A$ in this order so that $BCA=1$. Choose marked points $p,q,y$ in a disk in $S^2$ and a fourth marked point $z$ outside the disk. Prescribe the braid monodromies
\[
 \rho(B)=\sigma_1,\qquad \rho(C)=\sigma_2^2,\qquad
 \rho(A)=(\sigma_1\sigma_2^2)^{-1}.
\]
The retraction of $Q$ onto $B\vee C$ allows the prescribed braids to be realized by a map from $Q$ to the unordered configuration space of three points in the disk. Pulling back the tautological cover along this map gives a multisection, as in Akhmedov, Park, and Yeung~\cite[\S2]{APY}. Its union with the constant section at $z$ consists of one connected double section and two sections. Removing fiberwise normal disk neighborhoods of these three components produces the four-holed-sphere bundle $E\to Q$. The twist enclosing $q,y$ also occurs in \cite[\S5, Lemma~5.1]{Stein}. In Akhmedov's construction, the other base generator rotates all four boundary circles. The corresponding generator for $E$ exchanges $p,q$ by a half-twist.

The boundary circles at $p,q$ sweep out a circle bundle over a connected double cover $\widetilde Q\to Q$. The covering character is nontrivial on $A,B$ and trivial on $C$. Consequently, $\widetilde Q$ has four boundary circles and Euler characteristic $-2$, and hence is a four-holed sphere. Over $C$, the circles labeled $p,q$ sweep out two tori in the same boundary face of $E$.

For \(k\ge1\), let \(\mathcal E_k\to Q\) denote the bundle obtained by replacing the full twist \(\sigma_2^2\) over \(C\) by \(\sigma_2^{2k}\), with the half-twist over \(B\) unchanged. The fiber \(F\) is a four-holed sphere, and \(\mathcal E_1=E\). The multisection construction embeds \(\mathcal E_k\) in \(Q\times S^2\). Choose an embedding of \(Q\) in the interior of \(D^2\). The product \(D^2\times S^2\) is a tubular neighborhood of the round sphere in \(\mathbb R^3\times\{0\}\subset\mathbb R^4\), with normal frame given by the radial direction and the fourth coordinate direction. Rescaling the tubular neighborhood produces a smooth embedding \(\mathcal E_k\hookrightarrow\Int B^4\). For \(k=1\), denote the embedding by \(j\).

The total space \(\mathcal E_k\) has the homotopy type of a two-dimensional CW complex. Restrict the bundle to the graph spine \(B\vee C\) of \(Q\), replace the fiber \(F\) by a graph spine, and represent the two monodromies by homotopy equivalences of the fiber graph. Attach the mapping cylinder of each representative at both ends to a common copy of the fiber graph. The resulting two-dimensional complex is a homotopy model for \(\mathcal E_k\).

\subsection{Periodicity of the third boundary monodromy}
For $E=\mathcal E_1$, the mapping torus of the half-turn over $A$ is a single Seifert piece with circle fibers transverse to the pages \cite[\S2.1]{OAI}. Periodicity for other arcs and powers is considered after capping the unparametrized boundary circles by disks with marked centers and distinguishing $z$. The corner and bar attachments retain separately specified framing data.

Let $H_\alpha,H_\beta$ be positive half-twists about embedded arcs $\alpha,\beta$ with endpoints among $p,q,y$ and interiors disjoint from the remaining marked points. Prescribe $H_\alpha^h$ over $B$ and $H_\beta^{2k}$ over $C$, with $h$ odd and $k\in\Z$. In the torus double cover branched at the four marked points, the inverse images of $\alpha,\beta$ are simple closed curves with primitive homology classes $u,v$. Put $d=|u\cdot v|$.

\begin{figure}[htbp]
\centering
\begin{tikzpicture}[x=1cm,y=1cm,line cap=round,line join=round,font=\small,
  proj/.style={-{Stealth[length=1.5mm]},black!75},
  edgearrow/.style={-{Stealth[length=1.2mm]},thin,black!75}]
  \node at (0,2.09) {Cover of the base};
  \filldraw[fill=blue!7] (0,1.02) ellipse (2.12 and .74);
  \foreach \x/\name in {-1.08/\widetilde B,0/C_0,1.08/C_1}{
    \filldraw[fill=white] (\x,.99) ellipse (.35 and .24);
    \node at (\x,.99) {$\name$};
  }
  \node at (0,1.47) {$\widetilde Q$};
  \node[anchor=west] at (1.73,1.55) {$\widetilde A$};
  \draw[thin] (1.76,1.54) -- (1.62,1.49);
  \draw[proj] (0,.20) -- (0,-.43);
  \node[anchor=west] at (.08,-.10) {\scriptsize unbranched};
  \filldraw[fill=blue!7] (0,-1.21) ellipse (1.62 and .70);
  \foreach \x/\name in {-.70/B,.70/C}{
    \filldraw[fill=white] (\x,-1.23) ellipse (.33 and .25);
    \node at (\x,-1.23) {$\name$};
  }
  \node at (0,-1.52) {$Q$};
  \node[anchor=west] at (1.41,-.73) {$A$};
  \draw[thin] (1.43,-.77) -- (1.29,-.79);
  \begin{scope}[xshift=5.18cm]
    \node at (0,2.09) {Cover of a capped fiber};
    \filldraw[fill=teal!7] (-1.09,.35) rectangle (1.09,1.76);
    \draw[edgearrow] (-.30,.35) -- (.12,.35);
    \draw[edgearrow] (-.30,1.76) -- (.12,1.76);
    \draw[edgearrow] (-1.09,.84) -- (-1.09,1.17);
    \draw[edgearrow] (1.09,.84) -- (1.09,1.17);
    \node[anchor=west] at (1.15,1.08) {$T^2$};
    \foreach \x/\y/\name in {-.545/.70/z,.545/.70/p,-.545/1.41/q,.545/1.41/y}{
      \fill[teal!75!black] (\x,\y) circle (1.55pt);
      \node[anchor=west,inner sep=2pt] at (\x,\y) {$\name$};
    }
    \draw[proj] (0,.24) -- (0,-.38);
    \node[anchor=west] at (.08,-.06) {\scriptsize branched};
    \filldraw[fill=teal!7] (0,-1.22) circle (.76);
    \draw[dashed,thin,black!35] (-.76,-1.22) .. controls (-.38,-1.10) and (.38,-1.10) .. (.76,-1.22);
    \draw[thin,black!35] (-.76,-1.22) .. controls (-.38,-1.38) and (.38,-1.38) .. (.76,-1.22);
    \foreach \x/\y/\name in {-.36/-1.51/z,.22/-1.51/p,-.36/-.95/q,.22/-.95/y}{
      \fill[teal!75!black] (\x,\y) circle (1.55pt);
      \node[anchor=west,inner sep=1.7pt] at (\x,\y) {$\name$};
    }
    \node[anchor=west] at (.84,-1.22) {$S^2$};
  \end{scope}
\end{tikzpicture}
\caption{The left panel represents the unbranched double cover $\widetilde Q\to Q$ associated to the moving boundary circles at $p,q$. The circles $\widetilde A,\widetilde B$ have degree two over $A,B$, and $C_0,C_1$ have degree one over $C$. The right panel represents the branched double cover of the capped fiber $S^2$, with branch points $p,q,y,z$. Opposite edges of the rectangle are identified.}
\label{fig:bundle-covers}
\end{figure}
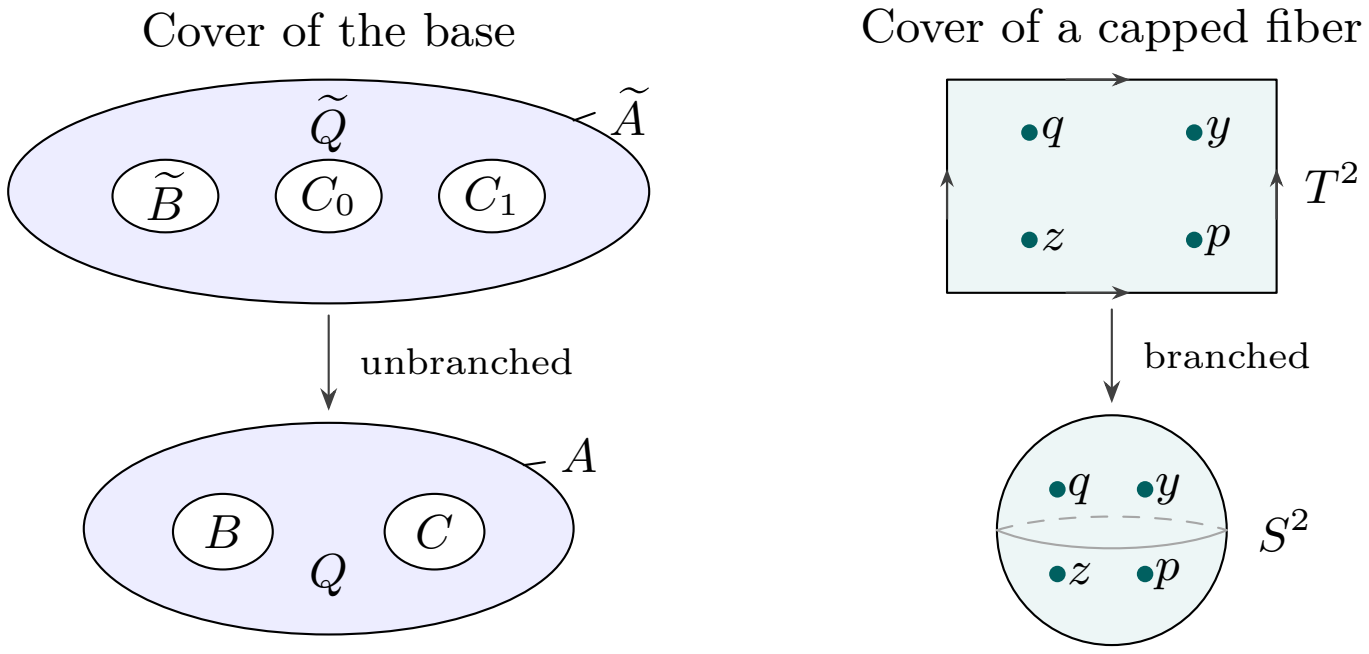

Figure~\ref{fig:bundle-covers} displays the branched double cover of the capped fiber and the unbranched double cover $\widetilde Q\to Q$. Akhmedov, Park, and Yeung~\cite[\S3]{APY} use the absolute trace of the monodromy lifted to the branched torus cover to distinguish spherical mapping classes. Here we use this trace to determine when the monodromy over $A$ is periodic.

\begin{samepage}
\begin{proposition}\label{prop:thirdface}
The monodromy over $A$, viewed on the marked sphere with $z$ fixed, is periodic precisely when $d=1$ and $hk=1$. The periodic monodromy has order two. In particular, for the adjacent arcs $pq,qy$ and a single positive half-twist over $B$, the only full-twist power over $C$ with periodic monodromy over $A$ is $k=1$.
\end{proposition}
\end{samepage}

\begin{proof}
In the branched torus model, choose the branch point over $z$ as origin. Translations by nonzero two-torsion points move $z$, and the two lifts of a linear representative differ by $-I$ \cite[\S2.2.5]{FM}. Consequently, the stabilizer of $z$ identifies with $\mathrm{PSL}(2,\Z)$. A positive half-twist about an arc lifts to a Dehn twist about the inverse image of the arc: the double cover of a disk branched at the two endpoints is an annulus. Under a compatible intersection convention, the homology action of a Dehn twist about a primitive class $w$ is $D_w(x)=x+(w\cdot x)w$. Multiplication of the two transvections yields
\[
  \operatorname{tr}(D_u^hD_v^{2k})=2-2hk\,d^2.
\]
Inversion preserves trace in $\mathrm{SL}(2,\Z)$. A noncentral matrix in $\mathrm{SL}(2,\Z)$ has finite projective order precisely when the absolute value of the trace is less than two. If $k=0$, the product is a nonzero twist. If $d=0$, then $v=\pm u$ and the product is a twist with odd exponent $h+2k$. If $kd\ne0$, the nontrivial transvections $D_u^h,D_v^{2k}$ have distinct fixed lines over $\Q$. An equality $D_u^hD_v^{2k}=\pm I$ would identify the fixed lines, a contradiction. Finite projective order is therefore equivalent to $|2-2hk d^2|<2$. Since $hk d^2$ is an integer, the strict inequality is equivalent to $hk d^2=1$, and hence to $d=1$ and $hk=1$. Conversely, when $hk d^2=1$, the product has trace zero and determinant one. Cayley--Hamilton gives $(D_u^hD_v^{2k})^2=-I$, so the projective order is two.
\end{proof}

For the adjacent arcs choose $u=(1,0)$, $v=(0,1)$ and $h=1$. A lift of the product around $BC$ has matrix and trace
\[
 \begin{pmatrix}1&1\\0&1\end{pmatrix}
 \begin{pmatrix}1&0\\-2k&1\end{pmatrix}
 =\begin{pmatrix}1-2k&1\\-2k&1\end{pmatrix},
 \qquad \operatorname{tr}=2-2k .
\]
At $k=2$ the return map is parabolic, and for $k\ge3$ the absolute trace exceeds two. Absolute trace is invariant under conjugacy, inversion, and choice of lift. Consequently, the bundles for $k\ge2$ are pairwise inequivalent under fiber-preserving diffeomorphisms preserving $A$ setwise. The monodromy actions on fiber homology agree for all $k$. In \cite[\S5]{Stein}, the twist power varies with fixed marked contact boundary. For $\mathcal E_k$, the third return map varies with $k$, so the knot-bar attachments would require new boundary identifications.

\subsection{The twist exponent in the fundamental group}
For the bundles $\mathcal E_k$ associated to the adjacent arcs $pq,qy$, the lower central series $\Gamma_1G=G$, $\Gamma_{j+1}G=[G,\Gamma_jG]$ determines $k$ from the unmarked fundamental group.

\begin{proposition}\label{prop:stein-braid-power}
For each \(k\ge1\), the boundary spinal open book of \(\mathcal E_k\) supports a contact structure \(\xi_k\). The manifold \(\mathcal E_k\) is an aspherical Stein filling of \((\partial\mathcal E_k,\xi_k)\) and embeds smoothly in the standard \(B^4\). For every $k\ge1$,
\[
 H_1(\mathcal E_k;\Z)\cong\Z^4,\qquad H_2(\mathcal E_k;\Z)\cong\Z^5 .
\]
Set $G_k=\pi_1(\mathcal E_k)$. The second lower central quotient satisfies
\[
 \Gamma_2G_k/\Gamma_3G_k\cong\Z\oplus\Z/2\oplus\Z/k .
\]
In particular, the total spaces $\mathcal E_k$ are pairwise homotopy inequivalent.
\end{proposition}

\begin{proof}
The base $Q$ and fiber $F$ retract onto graphs. The homotopy exact sequence of the bundle therefore gives $\pi_i(\mathcal E_k)=0$ for $i\ge2$. The absence of singular fibers and the nonempty fiber boundary make $\mathcal E_k\to Q$ an allowable bordered Lefschetz fibration. After rounding corners, \cite[Theorem~1.24]{LVW} supplies a Stein structure inducing the supported contact structure $\xi_k$ on the boundary. Section~\ref{subsec:bundleconstruction} constructs the smooth embedding in $\Int B^4$.

On fiber homology, the half-twist exchanges $p,q$ and the full twist acts trivially. The coinvariant group is free on $p=q$ and $y$. The two base generators contribute a free summand of rank two, so $H_1(\mathcal E_k;\Z)=\Z^4$. For second homology, put \(M=H_1(F;\Z)\), freely generated by \(p,q,y\), with the fourth meridian \(z=-p-q-y\). Over the graph \(B\vee C\), the Mayer--Vietoris sequence identifies \(H_2(\mathcal E_k;\Z)\) with the kernel of
\[
   M\oplus M\longrightarrow M,\qquad
   (u,v)\longmapsto (B_*-1)u+(C_*-1)v .
\]
The equality \(H_2(F)=0\) removes the degree-two vertex terms, and the displayed map records the differences of the endpoint inclusions for the two edges. Since \(C_*=1\), the kernel is \(M^{B_*}\oplus M\). The invariant subgroup \(M^{B_*}\) is free on \(p+q,y\), so the kernel has rank five.

Choose a basepoint near the outer boundary circle $z$, fixed by both braid representatives. The group $G_k$ is then a semidirect product of the free fiber group on $p,q,y$ by the free base group on $b,c$. Set $w=qy$. For transport by $b^{-1}(\,\cdot\,)b$ and $c^{-1}(\,\cdot\,)c$, the Artin action gives
\[
\begin{array}{c|ccc}
 &p&q&y\\ \hline
 b &pqp^{-1}&p&y\\
 c &p&w^kqw^{-k}&w^kyw^{-k}
\end{array}
\]
from the half-twist on $p,q$ and the full twist on $q,y$. The six displayed conjugation relations present $G_k$.

In $G_k/\Gamma_3G_k$, the commutators $[s,t]=sts^{-1}t^{-1}$ are central. Put $x=p$ and $\delta=[b,x]$. The relation $b^{-1}qb=p$ implies $q=bpb^{-1}=x\delta$. Centrality of $\delta$ implies $[p,q]=1$. The relation $b^{-1}pb=pqp^{-1}$ therefore reduces to $x\delta^{-1}=x\delta$, or $\delta^2=1$. The relation $b^{-1}yb=y$ gives $[b,y]=1$. The relation $c^{-1}pc=p$ gives $[c,x]=1$; centrality of $\delta$ then implies $[c,q]=1$. The relation for $q$ gives $[w,q]^k=[y,q]^k=1$, hence $[x,y]^k=1$. Finally, $[w,y]^k=[q,y]^k=[x,y]^k=1$, so the relation $c^{-1}yc=w^kyw^{-k}$ gives $[c,y]=1$.

Eliminating $q$ leaves exactly the relations $[b,y]=[c,x]=[c,y]=1$, $[b,x]^2=1$, and $[x,y]^k=1$. The free class-two nilpotent group on $x,y,b,c$ has commutator subgroup free abelian on the six basic commutators. Three basic commutators, $[b,y],[c,x],[c,y]$, vanish in the quotient. Among the remaining three, $[b,c]$ generates a free summand, $[b,x]$ has order two, and $[x,y]$ has order $k$. The torsion subgroup therefore has order $2k$ and determines $k$ from $G_k$. For $E=\mathcal E_1$, the torsion subgroup is generated by $[b,x]$, the commutator determined by the half-twist action.
\end{proof}

\subsection{Braided surfaces in \texorpdfstring{\(\Sigma_g\times S^2\)}{a product of surfaces}}\label{subsec:closed-braids}

Smith used braids to construct connected symplectic surfaces in
\(\Sigma_g\times S^2\) \cite[Proposition~1.2]{SmithSurfaces}.
Hays and Park extended the construction to products of surfaces,
allowing disconnected braids \cite[\S3, Remark~10]{HaysPark}.
We prescribe the braiding on a pair of pants and recover the
full-twist exponent \(k\) from the abstract group of the complement.

Let \(\Sigma_g\) be the closed oriented surface of genus \(g\) and
write \(s=[\Sigma_g\times\{*\}]\).

\begin{theorem}\label{thm:closed-braid-exteriors}
For each \(g\ge2\) there are smooth braided surfaces
\(B_{g,k}\subset\Sigma_g\times S^2\), \(k\ge1\), with two section
components of class \(s\) and a connected double section of class \(2s\)
and genus \(2g-1\). On a fixed pair of pants \(Q\subset\Sigma_g\), their
exteriors are the bundles \(\mathcal E_k\). The group \(G_{g,k}\) of
the complement satisfies
\[
 G_{g,k}^{\mathrm{ab}}\cong\Z^{2g+2},\qquad
 \Gamma_2G_{g,k}/\Gamma_3G_{g,k}
 \cong \Z^{\binom{2g}{2}-1}\oplus\Z/2\oplus\Z/k .
\]
In particular, for fixed \(g\) no homeomorphism of \(\Sigma_g\times S^2\)
carries \(B_{g,k}\) to \(B_{g,\ell}\) when \(k\ne\ell\), even if the
components are unlabeled.
\end{theorem}

\begin{proof}
Let \(D\subset S^2\) be the disk containing \(p,q,y\), and take the
configuration map \(u_k\) of Section~\ref{subsec:bundleconstruction}
with monodromies \(\sigma_1,\sigma_2^{2k}\). Choose it independent of
the inward normal coordinate on boundary collars of \(Q\), and constant
on a small disk in its interior. These choices can be made by a homotopy
supported in the collars and an interior disk. The double
\(Q\cup_{\partial Q}(-Q)\) is \(\Sigma_2\). Use \(u_k\) on both copies.
The collar condition makes the doubled map smooth. For \(g>2\), replace
the interior of the chosen disk in the second copy by a genus-\((g-2)\)
surface with one boundary circle, extending the configuration constantly
over this surface. Denote the resulting map to the unordered triples in
\(\Int D\) by \(u_{g,k}\).

Let \(i:Q\hookrightarrow\Sigma_g\) be the inclusion of the first copy.
Mapping the added surface to the disk relative to its boundary and
folding the double onto its first copy gives a retraction
\(r:\Sigma_g\to Q\). Thus \(ri=\id_Q\) and \(u_{g,k}=u_k\circ r\). In each sphere
fiber take the three points specified by \(u_{g,k}\), together with
the fixed point \(z\) outside \(D\). Their union is \(B_{g,k}\).
The permutation image is generated by the transposition of \(p,q\).
Consequently the sheets at \(p,q\) form a connected unbranched double
cover of \(\Sigma_g\), of Euler characteristic \(2(2-2g)\), and the
other two sheets are sections. Each moving component lies in
\(\Sigma_g\times D\), whose projection to \(\Sigma_g\) is a homotopy
equivalence. Its degree over the base therefore gives the asserted
multiple of \(s\). The constant section has class \(s\) as well.
Remove open fiber disks around the four sheets and denote the resulting
compact exterior by \(C_{g,k}\). Its restriction to \(i(Q)\) is
\(\mathcal E_k\).

Write \(N=\pi_1(F)\) for the free group on the three fiber meridians
\(p,q,y\), \(\Lambda=\pi_1(Q)\), and \(\Pi=\pi_1(\Sigma_g)\). A constant
point off \(D\) and away from \(z\) gives compatible sections of the two
complement bundles. Since their bases have trivial \(\pi_2\), their
fundamental groups are the split extensions
\[
 G_k=\pi_1(\mathcal E_k)=N\rtimes\Lambda,\qquad
 G_{g,k}=N\rtimes\Pi .
\]
The action of \(\Pi\) on \(N\) factors through \(r_*:\Pi\to\Lambda\).
In particular, \(\ker r_*\) centralizes \(N\). The maps induced by \(i\)
and \(r\) are the identity on \(N\) and exhibit \(G_k\) as a retract of
\(G_{g,k}\). On \(H_1(F)\) the only coinvariant relation is \(p=q\), as
in Proposition~\ref{prop:stein-braid-power}. Abelianizing the second
split extension therefore gives \(H_1(C_{g,k};\Z)=\Z^2\oplus\Z^{2g}\).

For a group \(P\) put \(L_2(P)=\Gamma_2P/\Gamma_3P\), and let
\[
 K_k=\ker\bigl(L_2(G_k)\longrightarrow L_2(\Lambda)\bigr).
\]
In the proof of Proposition~\ref{prop:stein-braid-power}, the free
generator \([b,c]\) maps to the generator of \(L_2(\Lambda)\). The
classes of \([b,p]\) and \([p,y]\) give \(K_k\cong\Z/2\oplus\Z/k\).
The retraction makes \(L_2(G_k)\to L_2(G_{g,k})\) injective, so both
cyclic summands retain their orders over the closed base.

We claim that \(L_2(G_{g,k})\) is the direct sum of this copy of
\(K_k\) and the image of \(L_2(\Pi)\) under the section. Indeed,
commutators are central modulo \(\Gamma_3\), so their classes are
bilinear in the two entries. They are generated by commutators of two
fiber elements, a fiber and a base element, or two base elements.
The first type belongs to \(K_k\). For \(n\in N\) and \(h\in\Pi\),
write \(h=i_*r_*(h)t\), where \(t\in\ker r_*\). Since \(t\) centralizes
\(N\), the class of \([n,h]\) equals that of \([n,i_*r_*(h)]\), which
also belongs to \(K_k\). Commutators of two base elements generate the
image of \(L_2(\Pi)\). Projection to \(\Pi\) kills \(K_k\) and is the
identity on the section, so the sum is direct.

The standard presentation of \(\Pi\) has \(2g\) generators
\(a_1,b_1,\ldots,a_g,b_g\) and relator \(\prod_{j=1}^g[a_j,b_j]\).
For the free group on these generators, \(L_2\) is free abelian on the
\(\binom{2g}{2}\) basic commutators. In the class-two quotient the
relator is central, so its normal closure imposes the single relation
\(\sum_{j=1}^g[a_j,b_j]=0\) in \(L_2\). This relation is primitive.
Thus \(L_2(\Pi)\) is free of rank \(\binom{2g}{2}-1\), which gives the
stated formula. Since the torsion subgroup has order \(2k\), we recover
the exponent from the group alone by
\[
 k=\frac{1}{2}\left|\operatorname{Tor}\bigl(\Gamma_2G_{g,k}/\Gamma_3G_{g,k}\bigr)\right|.
\]
An ambient homeomorphism carrying one surface to
another would identify their open complements, each of which retracts
onto its compact exterior by radial deformation in the punctured normal
disks. The induced group isomorphism would preserve this torsion order,
forcing \(k=\ell\).
\end{proof}

Akhmedov's cyclic multisections in \(\Sigma_g\times S^2\)
give the double section appearing in \(B_{g,k}\)~\cite{CyclicRuled}.
To see this, forget the sections at \(y\) and \(z\). The braid on
\(p,q\) over \(B\) is a half-twist. Over \(C\) the twist is supported
in a disk containing \(q,y\) and disjoint from \(p\), so forgetting
\(y\) makes the resulting two-strand braid trivial for every \(k\).
In a round disk, an unordered pair of distinct points can be deformed
to an antipodal pair on a fixed circle by first moving its midpoint
to the origin and then rescaling its separation. In a unit coordinate
on this circle, the resulting double section has equation
\(w^2=u(b)\), \(b\in\Sigma_g\). The map \(u:\Sigma_g\to S^1\) has
degree one on \(B\), so its cohomology class is primitive. This
identifies the double section up to fiberwise isotopy with the cyclic
model of degree two, after a choice of basis on the base. Akhmedov
gave handle decompositions of the cyclic multisection exteriors
\(M_{g,p}\) in~\cite{FakeQuadricsHandles}. Akhmedov, Akbulut, and
Y{\i}ld{\i}z determined their minimal handle counts
in~\cite[Theorem~1.1]{AAYHandles}. In particular, restoring the
neighborhoods of the two sections in \(C_{g,k}\) recovers \(M_{g,2}\).

In the degree-four construction of \emph{Braided multisections and
aspherical Stein fillings}, Akhmedov pairs a Dehn twist enclosing two
holes with a rotation that cycles all four. Removing a connected
four-section and a regular sphere fiber gives aspherical Stein fillings
of a fixed contact three-manifold~\cite[Theorem~1.2 and \S5]{Stein}.
In Theorem~\ref{thm:closed-braid-exteriors} the half-twist exchanges
only \(p,q\). Keeping the sections at \(y,z\) gives a three-component
surface whose exterior group detects \(k\).

The same configuration gives a fiberwise branched double cover, as in
the product constructions of~\cite{Braided}. Identify
\(S^2=\mathbb C\cup\{\infty\}\) with \(z=\infty\). For each triple
\(S=u_{g,k}(b)\), take the smooth projective completion of
\[
 v^2=\prod_{\alpha\in S}(w-\alpha).
\]
The coefficients depend smoothly on \(b\), and the roots remain
distinct. Projection to \(w\) gives a double cover of each sphere
branched at its four marked points. These maps assemble into a
branched cover \(Z_{g,k}\to\Sigma_g\times S^2\) with branch locus
\(B_{g,k}\).

\begin{corollary}\label{cor:closed-braid-covers}
The manifolds \(Z_{g,k}\) are closed torus bundles over \(\Sigma_g\) with
\[
 H_1(Z_{g,k};\Z)\cong\Z^{2g}\oplus\Z/(2k).
\]
For fixed \(g\) their first homology groups distinguish their
homeomorphism types.
\end{corollary}

\begin{proof}
The double cover of a sphere branched at four points has genus one.
The ramification point over \(z\) gives a section. Choose a finite
\(w_*\) outside the disk containing the three roots. A continuous choice
of \(\sqrt{w_*-\alpha}\) on that disk gives a sheet over \(w_*\) by
multiplying the three square roots. This selects the lifts of the braid
generators supported over the braid disks. As in the proof of
Proposition~\ref{prop:thirdface}, a positive half-twist lifts to a
Dehn twist, and the lifts of the two adjacent arcs meet once. In the
resulting fiber basis \(e_1,e_2\), the homological monodromy is
generated by
\[
 U=\begin{pmatrix}1&1\\0&1\end{pmatrix},\qquad
 V=\begin{pmatrix}1&0\\-2k&1\end{pmatrix}.
\]
Indeed these are the two generators on \(Q\), and \(r_*\) is onto.
The section splits off \(H_1(\Sigma_g;\Z)\). The fiber contribution
is the quotient of \(\Z^2\) by the images of \(U-I\) and \(V-I\),
generated respectively by \(e_1\) and \(2k e_2\). This gives the
formula.
\end{proof}

For \(g=2\) the branch locus is
\(\Sigma_2\sqcup\Sigma_2\sqcup\Sigma_3\), and the first homology of its
double cover is \(\Z^4\oplus\Z/(2k)\). Genus two is the least genus of
a closed base over which these four marked points can move without
collisions while retaining the prescribed braids on \(Q\). Indeed,
\(\pi_1(S^2)\) and \(\pi_1(T^2)\) are abelian, whereas \(U\) and \(V\)
above fail to commute even in \(\mathrm{PSL}(2,\Z)\) for \(k\ge1\).

\section{Cap tori and knot substitutions}\label{sec:torus}

Fix \(E=\mathcal E_1\). For knots \(K_0,K_1\subset S^3\), let
\(X(K_0,K_1)\) be the closed manifold obtained from \(E\) using the
rotating-disk collars, the corner filling with meridian \(x_7+2x_0\),
and the bar attachments of \cite[Table~2]{OAI}, with \(K_0,K_1\)
in bars \(03,12\), respectively. Use the cap meridians
\(m_j=\{*\}\times S^1\) specified by the boundary trivializations
following \cite[(2.3)]{OAI}. With these markings, \(X(K_0,K_1)\)
is simply connected and has Euler characteristic two, hence is a
homotopy four-sphere \cite[Proposition~2.3]{OAI}. Write \(U\) for
the unknot.

\subsection{The four tori in the punctured-sphere bundle}
\begin{figure}[htbp]
\centering
\begin{tikzpicture}[x=1cm,y=1cm,line cap=round,line join=round,font=\small]
  \foreach \shiftx/\twistcenter/\lab in {0/-.55/B,5.0/.55/C}{
    \begin{scope}[xshift=\shiftx cm]
      \draw[fill=black!3] (0,0) ellipse (2.12 and .91);
      \draw[dashed,teal!70!black,fill=teal!9] (\twistcenter,0) ellipse (1.03 and .59);
      \foreach \xpos/\holelabel in {-1.1/p,0/q,1.1/y}{
        \draw[fill=white] (\xpos,0) circle (.23);
        \node at (\xpos,0) {$\holelabel$};
      }
      \node at (1.76,.37) {$z$};
      \node[anchor=south] at (0,.96) {fiber $F$ over $\lab$};
    \end{scope}
  }
  \draw[-{Stealth[length=1.4mm]},teal!70!black] (-.08,.20) .. controls (-.30,.52) and (-.79,.52) .. (-1.04,.22);
  \draw[-{Stealth[length=1.4mm]},teal!70!black] (-1.03,-.22) .. controls (-.79,-.52) and (-.30,-.52) .. (-.08,-.20);
  \draw[-{Stealth[length=1.4mm]},teal!70!black] (6.20,.16) arc[start angle=20,end angle=335,x radius=.70,y radius=.46];
  \draw[violet!75!black,line width=1pt] (3.90,0) circle (.29);
  \filldraw[fill=blue!7,draw=black] (2.50,-2.63) ellipse (2.48 and .80);
  \foreach \cx/\cname in {1.42/B,3.58/C}{
    \filldraw[fill=white,draw=black] (\cx,-2.63) ellipse (.39 and .29);
    \node at (\cx,-2.63) {$\cname$};
    \fill (\cx,-2.34) circle (1.1pt);
  }
  \node at (2.50,-2.69) {$Q$};
  \node[anchor=west] at (4.75,-3.12) {$A$};
  \draw[thin] (4.83,-3.08) -- (4.62,-3.045);
  \draw[-{Stealth[length=1.5mm]},black!75] (.26,-.99) -- (1.42,-2.31)
    node[midway,left=2pt] {$\pi$};
  \draw[-{Stealth[length=1.5mm]},black!75] (4.74,-.99) -- (3.58,-2.31)
    node[midway,right=2pt] {$\pi$};
\end{tikzpicture}
\caption{The bundle $E\to Q$ over $B,C$, with $z$ the outer boundary of each fiber. The half-twist over $B$ exchanges $p,q$. The full twist over $C$ fixes $p$, so the indicated circle sweeps out $T(p,C)$, parallel to the polygon-zero cap core. For this parallelism see
\cite[\S2.2, p.~15]{OAI}, and for the braided description see
\cite[\S2, p.~3]{AP}.}
\label{fig:braid-sweep}
\end{figure}
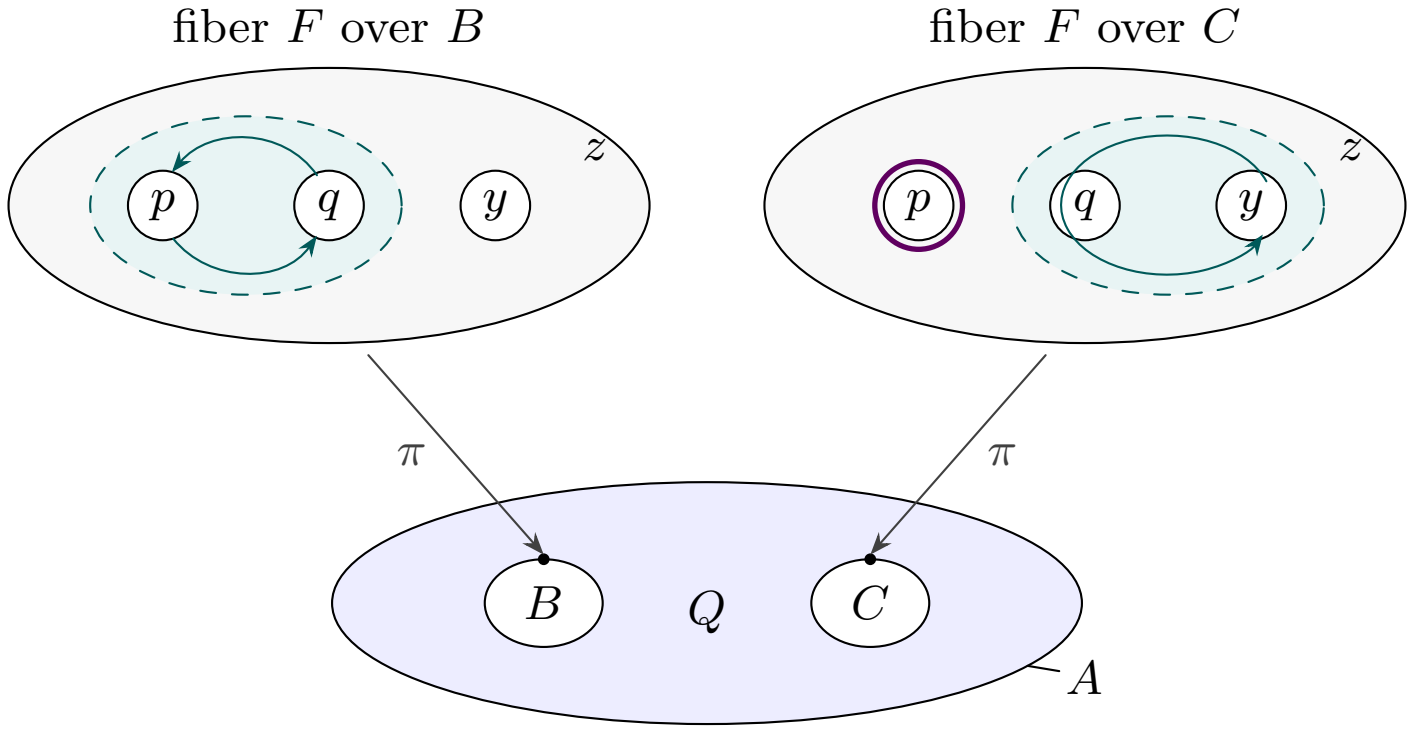

Label the four boundary circles of a fiber $F$ by $p,q,y,z$. Suppose transport around a boundary circle $L$ of $Q$ preserves the circle labeled $u$. Denote by $T(u,L)$ the torus traced by the circle labeled $u$ under transport around $L$. Collars in the fiber and base determine an interior parallel copy up to isotopy (Figure~\ref{fig:braid-sweep}). Orient $T(u,L)$ by the base direction followed by the positive puncture meridian.

\begin{proposition}\label{prop:swept}
In every knot-bar sphere the cap cores are parallel to four tori in the common bundle $E$. The correspondence is given by
\[
\begin{array}{c|cccc}
 \text{polygon} &0&1&2&3\\ \hline
 \text{interface} &05&13&14&24\\
 \text{torus in }E &T(p,C)&T(y,A)&T(y,B)&T(z,B)
\end{array}
\]
The four classes, together with $[T(q,C)]$, form a basis of $H_2(E;\Z)$.
\end{proposition}

\begin{proof}
Over $C$ the twist is supported on the disk containing $q,y$. The circle at $p$ meets the stationary region along interface $05$, away from the corner filling at $q$. The fixed circle at $y$ over $A$ gives interface $13$, and the stationary circles at $y,z$ over $B$ give interfaces $14,24$, respectively. The lists in \cite[(2.3)]{OAI} assign interfaces $05,13,14,24$ to polygons $0,1,2,3$. For each cap core, a collar followed by a cap radius gives the required parallelism up to parametrization.

Set \(M=H_1(F;\Z)\). The graph calculation in the proof of Proposition~\ref{prop:stein-braid-power} identifies \(H_2(E;\Z)\) with \(M^{B_*}\oplus M\). The two summands record the meridians swept around \(B\) and \(C\), respectively. Since \(z=-(p+q)-y\), the first summand has basis \(y,z\), and the second summand has basis \(p,q,y\). The circle bundle traced by $y$ over $Q$ has oriented boundary $T(y,A)\sqcup T(y,B)\sqcup T(y,C)$, so
\[
 [T(y,A)]=-[T(y,B)]-[T(y,C)] .
\]
Replacing $[T(y,C)]$ by $[T(y,A)]$ therefore gives the stated integral basis.
\end{proof}

\subsection{Removing the braided bundle from the contractible fillings}
Fix the embedding $j\colon E\hookrightarrow\Int B^4$ of Section~\ref{subsec:bundleconstruction}, and set
\[
 M=\partial E,\qquad D_E=\overline{S^4\setminus j(E)} .
\]
Regard $E$ as a compact manifold with corners rounded. Both $S^4$ and the ball containing $j(E)$ carry the standard smooth structures.

\begin{corollary}\label{cor:drilled}
The boundary $M$ is connected and $H_1(M;\Z)\cong\Z^9$. Choose the families $V_n,E_m$ of Theorem~\ref{thm:fixedinfinite} with the summand recovery of Corollary~\ref{cor:recover}. Insert a copy of $j(E)$ into a coordinate ball of each $V_n$, and let $R_n$ denote the closure of the complement of the inserted bundle in $V_n$. Then $\partial R_n=N\sqcup(-M)$, and every orientation-compatible gluing at $N$ gives
\[
                      R_n\cup_N E_m\cong D_E .
\]
The $R_n$ are pairwise nondiffeomorphic as compact manifolds with no boundary marking prescribed.
\end{corollary}

\begin{proof}
The horizontal boundary of \(E\) has three components, corresponding to the three monodromy orbits of fiber boundary circles. The vertical face over \(B\) meets all three horizontal components, and the vertical faces over \(A\) and \(C\) also meet the horizontal boundary. Thus \(M=\partial E\) is connected. Proposition~\ref{prop:stein-braid-power} gives $H_1(E)=\Z^4$ and $H_2(E)=\Z^5$. All five basis tori of $H_2(E)$ are parallel to tori on $M$, including $T(q,C)$ before the corner attachment. Consequently $H_2(E)\to H_2(E,M)$ is zero. The two-dimensional model of Section~\ref{subsec:bundleconstruction}, Poincaré--Lefschetz duality, and the universal coefficient theorem give
\[
 H_2(E,M)=H^2(E)=\Z^5,\qquad H_1(E,M)=H^3(E)=0.
\]
The exact sequence of the pair gives a short exact sequence
\[
 0\longrightarrow\Z^5\longrightarrow H_1(M)
   \longrightarrow\Z^4\longrightarrow0.
\]
Since $\Z^4$ is free, the sequence splits and $H_1(M)=\Z^9$.

By Theorem~\ref{thm:fixedinfinite}, $V_n\cup_N E_m\cong S^4$. The ball isotopy of Section~\ref{sec:glue} adjusts the diffeomorphism to identify the ball containing $j(E)$ with the fixed parametrized ball in $S^4$. Deleting the corresponding copies of $j(E)$ gives $R_n\cup_N E_m\cong D_E$.

A diffeomorphism $R_n\to R_m$ must preserve the boundary component $M$, since $H_1(M)=\Z^9$ and $H_1(N)=0$. Attach $E$ to the source with the original marking, and use the induced boundary diffeomorphism to specify the attachment to the target. The replacement changes only the interior of the chosen ball in $V_m$. Capping the modified local piece along the outer $S^3$ gives a closed manifold $Y$; orient the inserted copy of $E$ compatibly with the target. The resulting diffeomorphism is
\[
                         V_n\cong V_m\#Y .
\]
Van Kampen and Mayer--Vietoris give $\pi_1(Y)=1$ and $H_2(Y;\Z)=0$, since $V_n,V_m$ are contractible. Thus $Y$ is a homotopy four-sphere. Corollary~\ref{cor:recover}, applied to $V_n\#S^4\cong V_m\#Y$, gives $n=m$ and $[Y]_+=[S^4]_+$.
\end{proof}

\begin{samepage}
\subsection{Knot substitutions and polygon traces}
\subsubsection*{The trefoil and the figure-eight in a marked bar}
For a knot $K$, write the knot bar as $S^1\times H(K)$, where
$H(K)$ is the exterior of two parallel strands of a zero-framed long
knot. Write $\mu_K$ and $\lambda_K$ for the meridian and preferred
longitude of $K$. Set $G_K=\pi_1(S^3\setminus\Int\nu K)$ and let $a,b$ denote the two strand meridians. Cutting $H(K)$ along the annulus between the long-knot exterior and the thickened pair of pants gives \cite[(2.6)]{OAI}
\begin{equation}\label{eq:bar}
   \pi_1H(K)=F(a,b)*_{\langle ab\rangle=\langle\mu_K\rangle}G_K .
\end{equation}
The relation $a=1$ in \eqref{eq:bar} imposes $b=\mu_K$. Consequently, the quotient of $\pi_1H(K)$ by the normal closure of $a$ is isomorphic to $G_K$. For the trefoil and figure-eight used in \cite{Braided}, the Alexander polynomials are $t^2-t+1$ and $t^2-3t+1$ up to units. The corresponding determinants $3,5$ distinguish the marked factors.

\end{samepage}

The external circle $d$ on $\partial H(K)$ represents
$[a,\lambda_K^{\pm1}]$ up to conjugation and inversion
\cite[\S2.4]{OAI}. For nontrivial $K$, boundary incompressibility gives $\lambda_K\ne1$. The longitude has zero image under abelianization, whereas every nontrivial power of $\mu_K$ has nonzero image. Hence $\lambda_K\notin\langle\mu_K\rangle$. Also $a\notin\langle ab\rangle$ in $F(a,b)$. Thus $[a,\lambda_K^{\pm1}]$ is cyclically reduced of syllable length four in \eqref{eq:bar}, and every nonzero power of the commutator is nontrivial. Consequently $S^1\times d$ is $\pi_1$-injective in the bar.

\subsubsection*{Trefoil substitutions and polygon traces}
Fix the bundle $E=\mathcal E_1$ and the corner and cap attachments. Replace the unknot in bar $03$ by the right-handed trefoil $T$, and choose either $U$ or $T$ for bar $12$. Proposition~\ref{prop:swept} identifies $T(p,C)$ as a parallel copy of the polygon-zero cap core.

The calculations take place over $\overline{\Q}$ and use ordinary $\mathrm{SL}_2$ trace matching at the interfaces. Write $x,y,u,v$ for the traces on polygons $0,1,2,3$ and $c_0,c_1$ for the knot-meridian traces in bars $03,12$. For a knot $K$ with regular semisimple meridian $\mu$ of trace $c$ and preferred longitude $\lambda$, put $h_K=((\operatorname{tr}\lambda)^2-4)/(c^2-4)$. The coefficient $h_U$ is zero. On the irreducible component for $T$, the coefficient $h_T$ equals $P(c)^2$, with $P(c)=c^5-4c^3+3c$. Indeed, in the presentation $r^2=s^3$, choose $\mu=rs^{-1}$ and $\lambda=r^2\mu^{-6}$. The central element $r^2$ maps to $-I$, so for meridian eigenvalues $m,m^{-1}$ the coefficient is the square of $(m^6-m^{-6})/(m-m^{-1})=P(c)$. A generic meridian trace is realized by the matrices
\[
 r=\begin{pmatrix}0&-1\\1&0\end{pmatrix},\qquad
 s=\begin{pmatrix}0&-m\\m^{-1}&1\end{pmatrix}.
\]
The matrices satisfy $r^2=s^3=-I$ and have meridian trace $c=m+m^{-1}$. Moreover, $\operatorname{tr}[r,s]-2=c^2-3$, so $r,s$ have no common eigenline precisely when $c^2\ne3$. The scalar matching locus below is restricted by $c_i^2\ne4$ for $i=0,1$, and by $c_i^2\ne3$ whenever $K_i=T$. Removing the excluded trace values does not change the genus or dominance conclusions.

Put $D(a,b,c)=a^2+b^2+c^2-abc-4$, and let $z$ denote twice the product trace in bar $45$ minus $ux$. The scalar matching equations are those of OpenAI
\cite[\S3.3, (3.6)--(3.7)]{OAI}. In our notation \(u,v,z\) correspond
to \(X,Y,Z\) there, and the equations read
\begin{equation*}
\begin{aligned}
 x-2&=h_{K_0}D(x,y,c_0), & y-2&=h_{K_1}D(u,v,c_1),\\
 z^2&=(u^2-4)(x^2-4)+4(v-2).
\end{aligned}
\end{equation*}

OpenAI proves algebraic independence of the four polygon traces
for generic active knot characters \cite[Proposition~3.2(1)]{OAI}.
Here \(h_{K_0}=P(c_0)^2\). For \(h_{K_1}=0\) we compute the genus
of the projected curve. For \(h_{K_1}=P(c_1)^2\) we verify
algebraic independence directly for the two trefoils.

\begin{proposition}\label{prop:trefoil-traces}
For \(X(T,U)\), restrict to irreducible trefoil characters in bar \(03\). The Zariski closure of the projection of the scalar matching locus to the \((c_0,x)\)-plane is an irreducible curve. The smooth projective model of the curve has genus five. The scalar matching equations give \(y=2\), and \(x^2\) is nonconstant on the curve. For \(X(T,T)\), with irreducible trefoil characters in both knot bars, the scalar matching locus has a component carrying the algebraically independent functions \(x^2,y^2,u^2,v^2\).
\end{proposition}

\begin{proof}
For $X(T,U)$ the second equation gives $y=2$, and the first equation becomes $x-2=P(c_0)^2(x-c_0)^2$. For every solution of the first equation, the choices $u=3$, $z=0$ and $v=2-5(x^2-4)/4$ satisfy the third equation. The substitution $w=2P(c_0)^2(x-c_0)-1$ gives the birational model
\[
 w^2=f(c_0),\qquad f(c)=1+4(c-2)P(c)^2.
\]
The polynomial $f$ has degree eleven. Reduction modulo $3$ preserves the degree, and $f+(c-1)f'\equiv1\pmod3$, so $f$ is square-free. In particular, $f$ is not a square in $\overline{\Q}(c_0)$, and the equation $w^2=f(c_0)$ defines an irreducible curve. The induced double cover from the smooth projective model to $\mathbb P^1$ is branched at the eleven roots of $f$ and at infinity. Riemann--Hurwitz gives genus five. A constant value of $x$ cannot satisfy the first equation identically in $c_0$.

For $X(T,T)$ choose $x,y,u,v$ algebraically independent over $\Q$. The first two equations are monic of degree twelve in $c_0,c_1$, respectively, and therefore have roots over an algebraic closure of $\Q(x,y,u,v)$. The third equation determines $z$ up to sign. Neither meridian trace is algebraic over $\Q$, since a constant root would impose a nonzero polynomial relation on the chosen polygon traces. In particular, the roots satisfy $c_i^2\ne3,4$ for $i=0,1$.

The resulting characters are realized separately on the three bars. Given $M=\operatorname{diag}(m,m^{-1})$ of trace $c_0$, choose a determinant-one matrix $A$ with diagonal entries $a,d$ satisfying $a+d=x$ and $m^{-1}a+md=y$. The coefficient determinant is $m-m^{-1}\ne0$, since $c_0^2\ne4$. Off-diagonal entries $1,ad-1$ then give determinant one. The matrix $B=A^{-1}M$ has trace $y$ and satisfies $AB=M$, as required by \eqref{eq:bar}. Applying the same matrix construction with polygon traces $u,v$ and meridian trace $c_1$ realizes bar $12$. On bar $45$, diagonalize the generator of trace $u$, prescribe trace $x$ for the second generator, and prescribe product trace $(z+ux)/2$. The third equation gives commutator trace $v$. Consequently a component of the scalar matching locus maps dominantly to the four polygon traces, and the functions $x^2,y^2,u^2,v^2$ are algebraically independent.
\end{proof}

\subsubsection*{Matching the polygon circles}
For the ordinary \(\mathrm{SL}_2\) lifts used above, call a match
\emph{strict} if the matrices assigned to the two occurrences of a
polygon circle are conjugate, with inversion allowed when the
orientations disagree. In polygon \(1\), the self circle \(b\) of
bar \(03\) is matched to the external circle of bar \(12\). In
polygon \(0\), the self circle \(a\) of bar \(03\) and the external
circle \(d\) of the same bar have common trace \(x\)
\cite[\S\S2.4, 3.3]{OAI}.

\begin{lemma}\label{lem:unknot-strict-match}
Let \(K\subset S^3\) be a knot. For \(X(K,U)\), every strict match
along polygon \(1\) sends the external circle \(d\) of bar \(03\) to
the identity. In particular, if polygon \(0\) is also strictly
matched, its trace is \(2\) and the knot meridian in bar \(03\) has
trace \(2\).
\end{lemma}

\begin{proof}
The preferred longitude of the unknot is trivial. The external circle
of bar \(12\), a commutator with this longitude, thus has identity
holonomy. Strict matching forces \(\rho(b)=I\). The amalgamation
\(ab=\mu_K\) in \eqref{eq:bar} now gives
\(\rho(a)=\rho(\mu_K)\). In the peripheral subgroup the meridian
commutes with the preferred longitude. Since \(d\) is represented,
up to conjugation and inversion, by \([a,\lambda_K^{\pm1}]\), we
obtain \(\rho(d)=I\). Matching \(a\) to \(d\) on polygon \(0\)
gives the final assertion. The argument is a group identity and
also holds for matrices over the dual numbers.
\end{proof}

For \(K=T\), Proposition~\ref{prop:trefoil-traces} takes
\(c_0^2\ne4\). The lemma therefore excludes a strict match on the
entire regular-meridian locus of its genus-five curve. In the scalar
equations, the same obstruction appears on setting \(c_0=x\) and
\(y=2\), which gives \(x-2=P(c_0)^2(x-c_0)^2=0\).

\subsubsection*{A formal family of matched polygon circles}
For \(X(T,T)\), fix \(c_0=c_1=3\) and write \(r=1/144\). Then
\(P(3)=144\), so \(h_T=r^{-2}\) in each bar. The scalar matching
equations reduce to
\begin{equation}\label{eq:trefoil-slice}
\begin{aligned}
 D(x,y,3)&=r^2(x-2),\\
 D(u,v,3)&=r^2(y-2),\\
 z^2&=(u^2-4)(x^2-4)+4(v-2).
\end{aligned}
\end{equation}
An explicit point, with all four polygon traces greater than \(2\), is
\[
 x_0=7+r^2,\qquad y_0=3,\qquad u_0=7+3r,\qquad v_0=3+r,
\]
where \(z_0\) is the positive square root in the last equation.
Indeed, \(D(x,3,3)=(x-2)(x-7)\). For the second equation use
\(D(2,v,3)=(v-3)^2\) and
\(D(3v-2,v,3)=D(2,v,3)\). Since \(u_0=3v_0-2\), this gives
\(D(u_0,v_0,3)=r^2=r^2(y_0-2)\). Both knot meridians lie on the
regular irreducible trefoil locus since \(3^2\ne3,4\).

Put \(k=\overline{\Q}\). The following statement concerns the
conjugacy classes of the individual polygon circles in the three bar
representations of Proposition~\ref{prop:trefoil-traces}.

\begin{proposition}\label{prop:formal-trefoil}
Fix \(u=u_0\) and set \(x=x_0+s\). There is a unique solution
\(y(s),v(s),z(s)\in k[[s]]\) of \eqref{eq:trefoil-slice}
with the indicated constant terms \(y_0,v_0,z_0\).
The bar representations can be chosen over \(k[[s]]\) so that the
occurrences of each individual polygon circle are conjugate up to
inversion in \(\mathrm{SL}_2(k[[s]])\).
\end{proposition}

\begin{proof}
The Jacobian of the left sides minus the right sides of
\eqref{eq:trefoil-slice} in \(y,v,z\) is lower triangular. At the
given point its determinant is
\[
      (2y_0-3x_0)(2v_0-3u_0)\,2z_0\ne0.
\]
The first two factors are \(-15-3r^2\) and \(-15-7r\), and
\(z_0>0\). At each order \(s^n\), the unknown coefficients of
\(y,v,z\) satisfy a linear system with this same constant Jacobian.
Induction gives existence and uniqueness.

Use the matrices in the proof of Proposition~\ref{prop:trefoil-traces}
over \(k[[s]]\). In each knot bar the meridian has fixed trace \(3\)
and distinct constant eigenvalues. The diagonal entries of the first
strand matrix are determined by the two prescribed strand traces,
with determinant equal, up to sign, to the difference of the meridian
eigenvalues. The same construction in bar \(45\) uses the two distinct
eigenvalues for the constant trace \(u_0\) and product trace
\((z+u_0x)/2\). Thus all the divisions in the matrix constructions
are by units.

For each polygon the reductions of its matrices have the same trace
and distinct eigenvalues, since \(x_0,y_0,u_0,v_0>2\).
The common characteristic polynomial therefore splits over \(k[[s]]\)
with roots whose difference is a unit. The two spectral idempotents
split each free rank-two module into free eigenlines. An eigenbasis
can be scaled to have determinant one. Matching the ordered roots
gives the asserted conjugacy, with the roots exchanged when the
circle orientation is reversed.
\end{proof}

Proposition~\ref{prop:formal-trefoil} concerns the individual
polygon circles. Since \(u(s)=u_0\), the coefficient of \(s\) in
\(u(s)^2\) vanishes. Evaluation along this family therefore cannot
extend to the localization of \cite[\S10.1, p.~124]{OAI} in which
the first coefficient of each squared polygon trace is inverted.

\subsubsection*{The polygon-zero cap and the closed gluing}
Write \(A=T^2\times D^2\) for the polygon-zero cap. Let \(e\) be the
empty filling and \(\tau\) one pair of oppositely oriented parallels of
its core, with the cap framing and one normal vector reflected on the
oppositely oriented copy. This is the convention of
\cite[Theorem~1.2]{OAI} and \cite[\S2, p.~3]{AP}. Both classes have
tridegree zero. Transporting the cap framing along the parallelism
of Proposition~\ref{prop:swept} gives the corresponding framed pair
on \(T(p,C)\) in the braided bundle.

For the spheres considered in \cite[proof of Theorem~1.2]{OAI},
paired parallels are compared with powers of the squared trace on
polygon \(0\). Akhmedov and Park describe the comparison of \(1\)
and \(x^2\) in \cite[\S2, p.~5]{AP}.

We first evaluate the classes in the cap alone. Ren's annular
supertrace on the ordinary rational skein lasagna module of \(A\) sends
\[
 e\longmapsto 1,\qquad \tau\longmapsto (t+t^{-1})^2
 \quad\text{in }\Q[t,t^{-1}]
\]
\cite[formula~(1)]{RenFragments}. Cutting the cap along
\(\{*\}\times S^1\times D^2\) cuts the two tori into two essential
circles in the solid torus. Their product cobordism gives the identity
on annular Khovanov homology, with annular graded trace
\((t+t^{-1})^2\).

More generally, let \(\tau_j\) consist of \(j\) oppositely oriented
pairs, with \(\tau_0=e\) and \(\tau_1=\tau\). Ren evaluates
\(\tau_j\) as \((t+t^{-1})^{2j}\) for all \(j\geq0\)
\cite[formula~(1) and the paragraph following it]{RenFragments}.

We now specialize these cap values to the two-trefoil family of
Proposition~\ref{prop:formal-trefoil}. Choose a root \(t_0\) of
\(t_0+t_0^{-1}=x_0\). Since \(1-t_0^{-2}\ne0\), there is a unique
\(t(s)\in k[[s]]^\times\) with this constant term and
\(t(s)+t(s)^{-1}=x_0+s\). Hence the cap values along the family are
\((x_0+s)^{2j}\). For every \(n\ge1\), the first \(n+1\) values
form a \(k\)-basis of \(k[s]/(s^{n+1})\). Indeed,
\(w=(x_0+s)^2-x_0^2=s(2x_0+s)\) is a parameter, and
\(1,(x_0^2+w),\ldots,(x_0^2+w)^n\) are obtained from the basis
\(1,w,\ldots,w^n\) by a unitriangular change of basis.
In particular the empty filling and one pair have linearly independent
values \(1,x_0^2+2x_0s\) modulo \(s^2\). These are evaluations in
the cap. The closed calculation also involves the exterior of the torus.

To state the remaining gluing problem, let \(X=X(T,T)\) and
\(W=X\setminus\Int A\), with the other three polygon caps in place.
Choose a disk \(\Delta\subset T^2\) about \(p_0\), and set
\(F_0=T^2\setminus\Int\Delta\). Attach \(\Delta\times D^2\) to
\(W\) along \(\Delta\times\partial D^2\). This is a 2-handle on the
meridian \(\{p_0\}\times\partial D^2\), with its product framing.
Denote the result by \(Y\). The remaining part of \(A\) is
\(F_0\times D^2\), and \(\partial Y\) is identified with
\(\partial(F_0\times D^2)\), after rounding corners. Choose disjoint
proper arcs \(\alpha_1,\alpha_2\) cutting \(F_0\) to a disk. The
three-balls \(\alpha_i\times D^2\) cut \(F_0\times D^2\) to a
four-ball. Thus the last attachments to \(Y\) are two 3-handles
along the spheres \(S_i=\partial(\alpha_i\times D^2)\), followed by
one 4-handle.

Write \(M=\mathcal S(Y)\) for the ordinary rational
\(\mathfrak{gl}_2\) skein lasagna module with empty boundary link.
Use \(V(X)\) for the summand of \(\mathcal S(X)\) in which the
homology class, homological degree, and quantum degree are all zero.
Grade \(M\) by the integral homology class of the filling, and write
\(M_0\) for the summand of class zero, with both Khovanov gradings
retained. Orient \(S_1,S_2\), and denote the operators of inserting
the corresponding once-dotted and undotted spheres in boundary
collars by \(P_i\) and \(B_i\), respectively. For each \(i\),
\(P_i\) is invertible in the local sphere algebra and both
operators shift the homology class by \([S_i]\)
\cite[Example~3.8 and Remark~3.9]{MWWHandles}. Define
\(D_i=P_i^{-1}B_i\), which preserves \(M_0\).

\begin{proposition}\label{prop:trefoil-cap-quotient}
In the marked decomposition above, gluing induces an isomorphism of
bigraded rational vector spaces
\[
        M_0/(D_1M_0+D_2M_0)\ \longrightarrow\ \mathcal S(X).
\]
In the convention in which an undotted sphere has quantum degree
\(-2\), the tridegree-zero part of the closed module is
\begin{equation}\label{eq:trefoil-zero-quotient}
       V(X)\ \cong\
       M_0^{0,0}/\bigl(D_1 M_0^{0,2}+D_2 M_0^{0,2}\bigr),
\end{equation}
where the superscripts denote homological and quantum degree.
\end{proposition}

\begin{proof}
Put \(H=F_0\times D^2\). Since \(X\) is a homotopy sphere
and \(H\) retracts onto a graph, Mayer--Vietoris for \(X=Y\cup H\)
gives an isomorphism \(H_2(\partial H;\Z)\to H_2(Y;\Z)\).
Cutting \(\partial H\) along \(S_1,S_2\) gives a three-sphere
with four open balls removed. Loops
through the two handles can be chosen to meet the corresponding
spheres once and to miss the other sphere. Hence the two oriented
spheres form a basis of \(H_2(Y;\Z)\).

The 3-handle formula imposes \(P_i=1\) and \(B_i=0\), and the
final 4-handle induces an isomorphism
\cite[Proposition~3.4, Remark~3.9 and Theorem~3.10]{MWWHandles}. For a homogeneous
\(m\) of homology class \(a[S_1]+b[S_2]\), put
\(\nu(m)=P_1^{-a}P_2^{-b}m\in M_0\) and extend linearly.
All the operators for distinct spheres commute by disjointness, and
those for a single sphere commute in its local algebra. Thus
\(\nu(P_i m)=\nu(m)\). Modulo the relations \(P_i=1\),
every \(m\) equals \(\nu(m)\), while \(\nu\) restricts to the identity
on \(M_0\). This identifies the quotient by the dotted relations
with \(M_0\). Since \(\nu(B_i m)=D_i\nu(m)\), the two remaining
images are precisely \(D_1M_0\) and \(D_2M_0\).
An undotted sphere has bidegree \((0,-2)\) and one dot raises quantum
degree by two \cite[\S2 and Example~3.8]{MWWHandles}. Hence \(P_i\)
has bidegree \((0,0)\) and \(D_i\) has bidegree \((0,-2)\).
Taking bidegree \((0,0)\) proves \eqref{eq:trefoil-zero-quotient}.
\end{proof}

Push the paired parallels across \(\partial A\) into a collar in \(W\).
Denote their class in \(M_0^{0,0}\) by \(\tau_Y\), and write \(e_Y\)
for the empty filling. The remaining closed calculation is whether
\[
  a e_Y+b\tau_Y\in D_1 M_0^{0,2}+D_2 M_0^{0,2}
       \quad\Longrightarrow\quad a=b=0
       \qquad (a,b\in\Q).
\]
By Proposition~\ref{prop:trefoil-cap-quotient} this condition is
equivalent to independence of the two classes in \(V(X)\).
Proposition~\ref{prop:formal-trefoil} gives the conjugacies for
the individual polygon circles. The cap evaluations come from
Ren's formula \cite[formula~(1)]{RenFragments}. It remains open
whether a nonzero pair \((a,b)\) satisfies the displayed membership
condition in the exterior module.

\section{A prescribed contractible submanifold}\label{sec:fixed}

Fix a smooth embedding $V\subset\Int A$ before constructing the cobordism from $\partial V$ to $S^3$.

\begin{proposition}\label{prop:prescribed}
Let $A$ and $V$ be compact contractible smooth four-manifolds, with $A$ oriented and $V$ smoothly embedded in $\Int A$. Let $S$ be a smooth homotopy four-sphere. Suppose $X$ is a smooth homotopy four-sphere and $X^\circ$ admits no smooth embedding in standard $S^4$. A cobordism $L$ from $\partial V$ to $S^3$ can be chosen so that
\[
 V\cup_{\partial V} L\cong\bigl(D(A)\# S\# X\bigr)^\circ,
 \qquad D(A)=A\cup_{\id}(-A).
\]
The gluing contains $A$ and preserves the prescribed embedding $V\subset\Int A$. Moreover, $V\cup_{\partial V}L$ is an exotic four-ball admitting no smooth embedding in standard $S^4$.
\end{proposition}

\begin{proof}
Fix a coordinate ball $D\subset\Int(-A)$ and form
\[
  R=(A\setminus\Int V)\cup_{\partial A}((-A)\setminus\Int D).
\]
Form $L$ by taking interior connected sums of $R$ with $S$ and $X$ in disjoint balls in $\Int(-A)\setminus D$. Reattaching $V$ along $\partial V$ gives $\bigl(D(A)\#S\#X\bigr)^\circ$, with the puncture determined by $D$. Van Kampen and Mayer--Vietoris show that $D(A)$ is a simply connected homology four-sphere, hence a homotopy sphere. Section~\ref{sec:glue} identifies the puncture topologically with $B^4$. The connected-sum region contributed by $X$ is an embedded copy of $X^\circ$. A smooth embedding of $V\cup_{\partial V}L$ in standard $S^4$ would restrict to a smooth embedding of $X^\circ$, contrary to the hypothesis. In particular, $V\cup_{\partial V}L$ is not diffeomorphic to $B^4$.
\end{proof}

For example, fix a doubly-null marked torus exterior \((C;\mu,\alpha,\beta)\) and let \(S=\Sigma_C(4_1)\), where \(4_1\) is the figure-eight knot, the closure of \((\sigma_1\sigma_2^{-1})^2\). The longitudinal gluing sends the knot meridian, circle factor, and preferred longitude to \(\alpha,\beta,\mu\), respectively. Anar and Azer Akhmedov prove that \(\Sigma_C(4_1)\) is a homotopy sphere \cite[Theorem~6.3]{AA}. Only the homotopy-sphere property of \(S\) enters Proposition~\ref{prop:prescribed}. For \(X\), one may use a sphere from the sequence specified in
\cite[Proposition~3.3 and Theorem~1.1]{OAI}, assuming the nonembedding
conclusion of \cite[Theorem~1.1(3)]{OAI}. Since \(X^\circ\) lies in
\(L\), every filling of \(L\) along \(\partial V\) also contains
\(X^\circ\).

Before taking connected sums, replace $V$ by a second contractible filling $V'$ of the common marked boundary. Capping $V'\cup R$ by $D$ gives a homotopy sphere. Indeed, van Kampen applied to the original filling $D(A)$ shows that the image of $\pi_1(\partial V)$ normally generates $\pi_1(R\cup_{S^3}D)$. Contractibility of $V'$ therefore implies $\pi_1(V'\cup R\cup D)=1$, and Mayer--Vietoris identifies the homology of the capped replacement with the homology of $D(A)$. If $D(A)$ is standard and the capped replacement is exotic, gluing to $R$ distinguishes the two marked fillings.

\section*{Acknowledgments}
Anar Akhmedov thanks Selman Akbulut for the questions that prompted this collaboration and for their early conversations about cork twists and contractible fillings.

Akhmedov and B.~Doug Park constructed small exotic four-manifolds in~\cite{APSmall,APOdd}. In the latter paper they used a two-strand braid to construct a symplectic torus in \(T^4\) that meets a coordinate torus in two points. Smoothing one intersection and blowing up the other gives the genus-two surface of square zero in \(T^4\#\overline{\mathbb{CP}}{}^2\) that they used to construct exotic smooth structures on \(\mathbb{CP}^2\#k\overline{\mathbb{CP}}{}^2\) for \(k=2\) and \(k=4\)~\cite[\S\S3, 9, 11]{APOdd}.

Akhmedov returned to the role of braided surfaces in small exotic four-manifolds in his G\"okova proceedings paper~\cite{Braided}. There he described the branch loci of double covers of \(T^2\times S^2\) as braided multisections and computed their braid monodromies for the trefoil and figure-eight knots. He later used braided multisections to construct aspherical Stein fillings~\cite{Stein}.

A full twist about two boundary components of a four-holed sphere appears both in Akhmedov's Stein filling construction~\cite[\S5, Lemma~5.1]{Stein} and in the construction of~\cite[\S2.1]{OAI}. In the former it is paired with a cyclic rotation of the four boundary components, and in the latter with a half-twist exchanging two of them.

\section*{AI disclosure}
We used a large language model (LLM) to prepare the figures, correct grammar, and check references. The mathematical ideas introduced in this paper are our own and build on our prior work, which is cited in the bibliography. We take full responsibility for the content of this paper.

\raggedbottom


\begin{thebibliography}{99}
\bibitem{AkZeeman} S. Akbulut, \href{https://www.selmanakbulut.com/papers/30.pdf}{\emph{A solution to a conjecture of Zeeman}}, Topology \textbf{30} (1991), 513--515.
\bibitem{AkCorks} S. Akbulut, \emph{Corks}, \href{https://arxiv.org/pdf/2406.15369}{arXiv:2406.15369v3}, June 11, 2025.
\bibitem{AkInfinite} S. Akbulut, \emph{On infinite order corks}, in \emph{Proceedings of the G\"okova Geometry-Topology Conference 2016}, G\"okova Geometry/Topology Conference (GGT), G\"okova, 2017, pp.~151--157, \href{https://arxiv.org/abs/1605.09348}{arXiv:1605.09348}.
\bibitem{AR} S. Akbulut and D. Ruberman, \emph{Absolutely exotic compact $4$-manifolds}, Comment. Math. Helv. \textbf{91} (2016), 1--19.
\bibitem{AkYasui} S. Akbulut and K. Yasui, \emph{Stein $4$-manifolds and corks}, J. G\"okova Geom. Topol. GGT \textbf{6} (2012), 58--79, \href{https://www.gokovagt.org/journal/2012/akbuyasu.html}{journal version}.
\bibitem{AY} S. Akbulut and E. Z. Y{\i}ld{\i}z, \emph{Knot concordances in $S^1\times S^2$ and exotic smooth $4$-manifolds}, J. G\"okova Geom. Topol. GGT \textbf{13} (2019), 41--52, \href{https://arxiv.org/abs/1901.00806}{arXiv:1901.00806}.
\bibitem{FakeQuadricsHandles} A. Akhmedov, \emph{Braided multisections and Akhmedov's fake quadrics}, 2026, \href{https://arxiv.org/abs/2611.06949}{arXiv:2611.06949}.
\bibitem{Stein} A. Akhmedov, \emph{Braided multisections and aspherical Stein fillings}, 2026, \href{https://arxiv.org/abs/2611.01833}{arXiv:2611.01833}.
\bibitem{CyclicRuled} A. Akhmedov, \emph{Braided multisections and symplectic four-manifolds with the rational cohomology of \(S^2\times S^2\)}, 2026, \href{https://arxiv.org/abs/2609.11727}{arXiv:2609.11727}.
\bibitem{Braided} A. Akhmedov, \href{https://gokovagt.org/proceedings/2025_Preview/Akhmedov_Online.pdf}{\emph{Braided surfaces and small exotic $4$-manifolds}}, in Proceedings of the 30th G\"okova Geometry-Topology Conference (G\"okova, 2025), pp.~74--97. \href{https://arxiv.org/abs/2610.00409}{arXiv:2610.00409} (2026).
\bibitem{AAYHandles} A. Akhmedov, S. Akbulut, and E. Z. Y{\i}ld{\i}z, \emph{Handlebodies for Akhmedov's fake quadrics}, preprint, December 2026, submitted to arXiv.
\bibitem{AA} Anar Akhmedov and Azer Akhmedov, \emph{Nonabelian torus exteriors in $S^4$ and torus replacement in four-manifolds}, preprint, 2026, \href{https://arxiv.org/abs/2609.25080}{arXiv:2609.25080}.
\bibitem{APSmall} A. Akhmedov and B. D. Park, \emph{Exotic smooth structures on small $4$-manifolds}, Invent. Math. \textbf{173} (2008), 209--223, \href{https://doi.org/10.1007/s00222-008-0118-x}{doi:10.1007/s00222-008-0118-x}.
\bibitem{APOdd} A. Akhmedov and B. D. Park, \emph{Exotic smooth structures on small $4$-manifolds with odd signatures}, Invent. Math. \textbf{181} (2010), 577--603, \href{https://doi.org/10.1007/s00222-010-0254-y}{doi:10.1007/s00222-010-0254-y}.
\bibitem{AP} A. Akhmedov and B. D. Park, \emph{Homotopy four-spheres, projective planes, and circle surgery}, \href{https://arxiv.org/abs/2612.08655v2}{arXiv:2612.08655v2}, December 8, 2026. Earlier version circulated as \emph{Homotopy four-spheres and connected sums of complex projective planes}.
\bibitem{APY} A. Akhmedov, B. D. Park, and S.-K. Yeung, \emph{Fibered-knot braids and symplectic fake quadrics}, 2026, \href{https://arxiv.org/abs/2611.31820}{arXiv:2611.31820}.
\bibitem{AuR} D. Auckly and D. Ruberman, \emph{Exotic families of embeddings}, in \emph{Frontiers in geometry and topology}, Proc. Sympos. Pure Math., vol.~109, Amer. Math. Soc., Providence, RI, 2024, 71--98, \href{https://arxiv.org/abs/2501.12673}{arXiv:2501.12673}.
\bibitem{BBFIPP} M. Bucher, M. Burger, R. Frigerio, A. Iozzi, C. Pagliantini, and M.~B. Pozzetti, \emph{Isometric embeddings in bounded cohomology}, J. Topol. Anal. \textbf{6} (2014), 1--25, \href{https://doi.org/10.1142/S1793525314500058}{DOI}.
\bibitem{Cerf} J. Cerf, \emph{Sur les difféomorphismes de la sphère de dimension trois ($\Gamma_4=0$)}, Lecture Notes in Math., vol.~53, Springer-Verlag, 1968.
\bibitem{DLVW} A. Daemi, T. Lidman, D. S. Vela-Vick, and C.-M. M. Wong, \emph{Ribbon homology cobordisms}, Adv. Math. \textbf{408} (2022), article 108580, \href{https://doi.org/10.1016/j.aim.2022.108580}{doi:10.1016/j.aim.2022.108580}.
\bibitem{DHL} N.~M. Dunfield, N.~R. Hoffman, and J.~E. Licata, \emph{Asymmetric hyperbolic L-spaces, Heegaard genus, and Dehn filling}, Math. Res. Lett. \textbf{22} (2015), 1679--1698, \href{https://arxiv.org/abs/1407.7827}{arXiv:1407.7827}.
\bibitem{FM} B. Farb and D. Margalit, \emph{A primer on mapping class groups}, Princeton Mathematical Series, vol.~49, Princeton University Press, Princeton, NJ, 2012.
\bibitem{FS} R. Fintushel and R. J. Stern, \emph{Knots, links, and $4$-manifolds}, Invent. Math. \textbf{134} (1998), 363--400, \href{https://doi.org/10.1007/s002220050268}{doi:10.1007/s002220050268}.
\bibitem{Freedman} M. H. Freedman, \emph{The topology of four-dimensional manifolds}, J. Differential Geom. \textbf{17} (1982), 357--453.
\bibitem{Froyshov} K. A. Fr{\o}yshov, \emph{Compactness and gluing theory for monopoles}, Geom. Topol. Monogr., vol.~15, 2008, viii+198 pp.
\bibitem{GabaiR} D. Gabai, \emph{Foliations and the topology of $3$-manifolds. III}, J. Differential Geom. \textbf{26} (1987), 479--536, \href{https://doi.org/10.4310/jdg/1214441488}{doi:10.4310/jdg/1214441488}.
\bibitem{Gompf} R. E. Gompf, \emph{Infinite order corks}, Geom. Topol. \textbf{21} (2017), 2475--2484, \href{https://arxiv.org/abs/1603.05090}{arXiv:1603.05090}.
\bibitem{GompfHandles} R. E. Gompf, \emph{Infinite order corks via handle diagrams}, Algebr. Geom. Topol. \textbf{17} (2017), 2863--2891, \href{https://arxiv.org/abs/1607.04354}{arXiv:1607.04354}.
\bibitem{GL} C. McA. Gordon and J. Luecke, \emph{Knots are determined by their complements}, J. Amer. Math. Soc. \textbf{2} (1989), 371--415.
\bibitem{HaysPark} C. S. Hays and B. D. Park, \href{https://doi.org/10.1090/S0002-9947-08-04717-X}{\emph{Non-isotopic symplectic surfaces in product $4$-manifolds}}, Trans. Amer. Math. Soc. \textbf{360} (2008), 5771--5788.
\bibitem{HIKMOT} N. Hoffman, K. Ichihara, M. Kashiwagi, H. Masai, S. Oishi, and A. Takayasu, \emph{Verified computations for hyperbolic $3$-manifolds}, Exp. Math. \textbf{25} (2016), 66--78, \href{https://doi.org/10.1080/10586458.2015.1029599}{DOI}.
\bibitem{HLL} J. Hom, A. S. Levine, and T. Lidman, \emph{Knot concordance in homology cobordisms}, Duke Math. J. \textbf{171} (2022), 3089--3131, \href{https://arxiv.org/abs/1801.07770}{arXiv:1801.07770}.
\bibitem{IKMT} N. Iida, H. Konno, A. Mukherjee, and M. Taniguchi, \emph{Diffeomorphisms of $4$-manifolds with boundary and exotic embeddings}, Math. Ann. \textbf{391} (2025), 1845--1897, \href{https://doi.org/10.1007/s00208-024-02974-x}{doi:10.1007/s00208-024-02974-x}.
\bibitem{KawHyperbolic} A. Kawauchi, \href{https://ir.library.osaka-u.ac.jp/repo/ouka/all/4930/ojm29_02_07.pdf}{\emph{Almost identical imitations of $(3,1)$-dimensional manifold pairs and the branched coverings}}, Osaka J. Math. \textbf{29} (1992), 299--327.
\bibitem{KawImitation} A. Kawauchi, \href{https://ir.library.osaka-u.ac.jp/repo/ouka/all/7102/ojm26_03_01.pdf}{\emph{An imitation theory of manifolds}}, Osaka J. Math. \textbf{26} (1989), 447--464.
\bibitem{KnotAtlasStevedore} The Knot Atlas, \emph{$6_1$}, \href{https://katlas.org/wiki/6_1}{knot table and braid representative}.
\bibitem{KnotAtlas} The Knot Atlas, \emph{K11n42}, \href{https://katlas.org/wiki/K11n42}{knot table and polynomial invariants}.
\bibitem{KMT} D. Kotschick, J. W. Morgan, and C. H. Taubes, \emph{Four-manifolds without symplectic structures but with nontrivial Seiberg--Witten invariants}, Math. Res. Lett. \textbf{2} (1995), 119--124.
\bibitem{LVW} S. Lisi, J. Van Horn-Morris, and C. Wendl, \emph{On symplectic fillings of spinal open book decompositions I: Geometric constructions}, \href{https://arxiv.org/abs/1810.12017v2}{arXiv:1810.12017v2}, April 3, 2026.
\bibitem{MWWHandles} C. Manolescu, K. Walker, and P. Wedrich, \emph{Skein lasagna modules and handle decompositions}, Adv. Math. \textbf{425} (2023), article 109071, \href{https://doi.org/10.1016/j.aim.2023.109071}{doi:10.1016/j.aim.2023.109071}.
\bibitem{MS} P. Melvin and H. Schwartz, \emph{Higher order corks}, Invent. Math. \textbf{224} (2021), 291--313, \href{https://arxiv.org/abs/1902.02840}{arXiv:1902.02840}.
\bibitem{OAI} OpenAI, \emph{Exotic four-spheres detected by Khovanov homology}, \href{https://github.com/openai/math/blob/231fff3d84657fd4e36282e32c099d048bbe6b68/preprints/Exotic-four-spheres-detected-by-Khovanov-homology-December-4-2026/paper.pdf}{preprint}, December 4, 2026.
\bibitem{RenFragments} Q. Ren, \emph{Diary 2: Fragments}, December 6, 2026, \href{https://web.stanford.edu/~qren18/blog/s4pc/2026-12-06-fragments.html}{online notes}.
\bibitem{SmithSurfaces} I. Smith, \href{https://msp.org/pjm/2001/198-1/pjm-v198-n1-p10-p.pdf}{\emph{Symplectic submanifolds from surface fibrations}}, Pacific J. Math. \textbf{198} (2001), 197--205.
\bibitem{Tange} M. Tange, \emph{Notes on Gompf's infinite order corks}, Michigan Math. J. \textbf{70} (2021), 3--21, \href{https://arxiv.org/abs/1609.04345}{arXiv:1609.04345}.
\bibitem{YasuiGenus} K. Yasui, \emph{Corks, exotic $4$-manifolds and genus functions}, \href{https://arxiv.org/abs/2501.18584}{arXiv:2501.18584}.
\end{thebibliography}
\end{document}